\documentclass[11pt]{amsart}

\usepackage{amsmath, amscd, amssymb}
\usepackage[frame,cmtip,arrow,matrix,line,graph,curve]{xy}
\usepackage{graphpap, color}
\usepackage[mathscr]{eucal}
\usepackage{verbatim}
\usepackage{enumerate}

\usepackage{a4wide}

\usepackage{float}
\usepackage{booktabs}
\usepackage{multirow}
\usepackage{tabularx}
\usepackage{tikz-cd, tikz}
\usepackage{colonequals}
\usepackage{subcaption}
\usepackage{needspace}

\usetikzlibrary{calc,arrows.meta,positioning, patterns, patterns.meta}
\usetikzlibrary{decorations.pathreplacing}
\usetikzlibrary{decorations.markings}
\usetikzlibrary{positioning,cd,arrows, patterns}
\usetikzlibrary{arrows.meta}
\usetikzlibrary{matrix,fit}

\usepackage{ytableau}
\usepackage{hyperref}
\usepackage{color}

\usepackage{marginnote}

\usepackage{lscape} 

\numberwithin{equation}{section}

\newtheorem{theorem}{Theorem}[section]
\newtheorem{corollary}[theorem]{Corollary}
\newtheorem{proposition}[theorem]{Proposition}
\newtheorem{lemma}[theorem]{Lemma}

\newtheorem{problem}[theorem]{Problem}

\theoremstyle{definition}

\newtheorem{example}[theorem]{Example}
\newtheorem{remark}[theorem]{Remark}

\newcommand\dyn[1]{\mathsf{#1}}

\DeclareMathOperator{\Lie}{\mathrm{Lie}}

\DeclareMathOperator{\ind}{\mathrm{ind}}

\DeclareMathOperator{\Cat}{Cat}
\DeclareMathOperator{\OG}{OG}

\def\C{\mathbb{C}}

\newcommand{\Hspace}{\mathscr{H}ess}

\def\sfL{\mathsf{L}}
\def\sfR{\mathsf{R}}

\newcommand{\RR}[1]{\mathscr{R}_{\dyn{#1}}}

\newlength\cellsize  

\savebox2{%
	\begin{picture}(18,18)\linethickness{0.6pt} %
		\put(0,0){\line(1,0){18}}
		\put(0,0){\line(0,1){18}}
		\put(18,0){\line(0,1){18}}
		\put(0,18){\line(1,0){18}}
\end{picture}}

\newcommand\cellify[1]{\def\thearg{#1}\def\nothing{}%
	\ifx\thearg\nothing\vrule width0pt height\cellsize depth0pt%
	\else\hbox to 0pt{\usebox2\hss}\fi%
	\vbox to \cellsize{\vss\hbox to \cellsize{\hss$_{#1}$\hss}\vss}}

\newcommand\tableau[1]{\vtop{\let\\=\cr
		\setlength\baselineskip{-1000pt}
		\setlength\lineskiplimit{1000pt}
		\setlength\lineskip{0pt}
		\ialign{&\cellify{##}\cr#1\crcr}}}

\tikzstyle{Dnode}=[draw, circle, inner sep = 0.07cm]
\tikzstyle{double line} = [
decoration={
	markings,
	mark=at position 0.55 with {\arrow[line width = 0.5pt,scale=1]{angle 90}}},
double distance = 1.5pt,
double=\pgfkeysvalueof{/tikz/commutative diagrams/background color},
postaction={decorate}
]

\newcommand{\Cdiagram}[2]{%
	\begingroup
	\pgfmathtruncatemacro{\n}{#1}%
	\pgfmathtruncatemacro{\twoN}{2*\n}%
	\begin{tikzpicture}[x=4mm,y=4mm]
		
		\foreach[count=\i from 1] \ai in {#2}{%
			\ifnum\ai>0
			\foreach \y in {1, ..., \ai}{%
				\filldraw[gray!40]  (\i-1, \twoN - \y -\i + 1) rectangle  (\i, \twoN - \y -\i) ;
			}%
			\fi
			\draw[thick] (\i-1, \i-1)--(\i,\i-1)--(\i,\i);
			
		}%
		
		\draw[step=1,black!40] (0,0) grid (\n,\twoN);
		\draw[thick] (0,0) rectangle (\n,\twoN);		
		
		\foreach[count=\i from 1] \ai in {#2}{%
			\draw[thick] (\i-1, \i-1)--(\i,\i-1)--(\i,\i);
			\draw[thick] (\i-1, \twoN-\i+1)--(\i-1,\twoN-\i)--(\i, \twoN-\i);
		}
		
		\draw[dashed] (0,0)--(\n,\n);
		\draw (0,\twoN)--(\n,\twoN-\n);
	\end{tikzpicture}%
	\endgroup
}

\makeatletter
\newcommand{\chibipart}[2]{%
	\ensuremath{\chi_{(\chibipart@part{#1}, \chibipart@part{#2})}}%
}
\newcommand{\chibipart@part}[1]{%
	\begingroup
	\edef\chibipart@tmp{\detokenize{#1}}%
	\edef\chibipart@zero{\detokenize{0}}%
	\ifx\chibipart@tmp\chibipart@zero
	\endgroup\emptyset
	\else
	\endgroup(#1)%
	\fi
}
\makeatother

\newcommand{\AdiagramBelow}[2]{%
	\begingroup
	\pgfmathtruncatemacro{\n}{#1}%
	\begin{tikzpicture}[x=4mm,y=4mm]
		
		\foreach[count=\i from 1] \ai in {#2}{%
			\ifnum\ai>0
			\foreach \y in {1, ..., \ai}{%
				\filldraw[gray!20]  (\i-1, \n - \y -\i + 1) rectangle  (\i, \n - \y -\i) ;
			}%
			\fi
			
		}%
		
		\draw[step=1,black!40] (0,0) grid (\n,\n);
		\draw[thick] (0,0) rectangle (\n,\n);		
		
	\end{tikzpicture}%
	\endgroup
}

\newcommand{\Bdiagram}[2]{%
	\begingroup
	\pgfmathtruncatemacro{\n}{#1}%
	\pgfmathtruncatemacro{\N}{2*\n+1}%
	\begin{tikzpicture}[x=4mm,y=4mm]
		
		\foreach[count=\i from 1] \ai in {#2}{%
			\ifnum\ai>0
			\foreach \y in {1, ..., \ai}{%
				\filldraw[gray!40]  (\i-1, \N - \y -\i + 1) rectangle  (\i, \N - \y -\i) ;
			}%
			\fi
			\draw[thick] (\i-1, \i)--(\i,\i )--(\i,\i+1);
			
		}%
		
		\draw[step=1,black!40] (0,0) grid (\n,\N);
		\draw[thick] (0,0) rectangle (\n,\N);		
		
		\foreach[count=\i from 1] \ai in {#2}{%
			\draw[thick] (\i-1, \i)--(\i,\i )--(\i,\i+1);
			\draw[thick] (\i-1, \N-\i+1)--(\i-1,\N-\i)--(\i, \N-\i);
		}
		
		\draw[dashed] (0,0)--(\n,\n);
		\draw (0,\N)--(\n,\N-\n);
		
	\end{tikzpicture}%
	\endgroup
}

\newcommand{\Ddiagram}[2]{%
	\begingroup
	\pgfmathtruncatemacro{\n}{#1}%
	\pgfmathtruncatemacro{\N}{2*\n}%
	\begin{tikzpicture}[x=4mm,y=4mm]
		\foreach[count=\i from 1] \ai in {#2}{%
			\ifnum\ai>0
			\foreach \y in {1,...,\ai}{
				\filldraw[gray!40]  (\i-1, \N - \y -\i + 1) rectangle  (\i, \N - \y -\i) ;
			}
			\fi
			\draw[thick] (\i-1, \i)--(\i,\i )--(\i,\i+1);
			
		}%
		
		\draw[step=1,black!40] (0,0) grid (\n,\N);
		\draw[thick] (0,0) rectangle (\n,\N);		
		
		\foreach[count=\i from 1] \ai in {#2}{%
			\draw[thick] (\i-1, \i)--(\i,\i )--(\i,\i+1);
			\draw[thick] (\i-1,\N-\i)--(\i, \N-\i)--(\i, \N-\i-1);
		}

		\draw[dashed] (0,0)--(\n,\n);
		\draw (0,\N)--(\n,\N-\n);		
		
	\end{tikzpicture}%
	\endgroup
}

\title{Tangent spaces of smooth Schubert varieties}

\author[J. Hong]{Jaehyun Hong}
\address{Center for Complex Geometry\\Institute for Basic Science\\Daejeon 34126\\Republic of Korea}
\email{jhhong00@ibs.re.kr}

\author[D. Lee]{Donggun Lee}
\address{June E Huh Center for Mathematical Challenges\\Korea Institute for Advanced Study\\Seoul 02455\\Republic of Korea}
\email{dglee@kias.re.kr}

\author[E. Lee]{Eunjeong Lee}
\address{Department of Mathematics\\Chungbuk National University\\Cheongju 28644\\Republic of
Korea}
\email{eunjeong.lee@chungbuk.ac.kr}

\date{\today}

\begin{document}
\begin{abstract}
	Let $G$ be a connected semisimple algebraic group over $\C$, and let $B \subset G$ be a Borel subgroup.
	For a smooth Schubert variety in $G/B$, its tangent space at the identity coset is a $B$-submodule of $\mathfrak{g}/\mathfrak{b}$.
	We call a $B$-submodule of $\frak g / \frak b$ \emph{realizable} if it occurs in this way.
	In this paper, we answer a question of Carrell~\cite{Carrell11} by giving explicit necessary and sufficient conditions for a $B$-submodule to be realizable in types $\mathsf B$, $\mathsf C$, and $\mathsf D$. Since every $B$-submodule is known to be realizable in type $\mathsf A$, this completes the classification in all classical types. As an application, we derive explicit formulas for the number of realizable $B$-submodules in types $\mathsf B$, $\mathsf C$, and $\mathsf D$.
	We also provide a complete list of realizable $B$-submodules in the exceptional types.
\end{abstract}

\maketitle
\setcounter{tocdepth}{1}
\tableofcontents

\section{Introduction}
Let $G$ be a connected semisimple complex algebraic
group, let $B\subset G$ be a Borel subgroup, and let $T\subset B$ be a maximal torus.
Let $W=N_G(T)/T$ be the Weyl group.  We denote the corresponding Lie algebras
by $\mathfrak g$, $\mathfrak b$, and $\mathfrak t$,
and let $\Phi^+$ and
$\Delta$ denote the sets of positive and simple roots determined
by $B$, respectively.

Following \cite{DMP92}, a \emph{Hessenberg space} is a $B$-submodule
$H\subseteq\mathfrak g$ containing $\mathfrak b$.
Let $q\colon\mathfrak g\to\mathfrak g/\mathfrak b$
be the quotient map, and identify
$T_e(G/B)=\mathfrak g/\mathfrak b$, where $e=B/B$ is the identity coset.
For $w\in W$ such that $X(w)=\overline{BwB/B}$ is smooth,
define
\[
H_w \colonequals q^{-1}(T_eX(w)).
\]
Since $T_eX(w)$ is a $B$-submodule of $\mathfrak g/ \mathfrak b$, $H_w$ is a Hessenberg space.
Writing $\Hspace$ for the set of Hessenberg spaces in
$\mathfrak g$, we obtain a map
\[
\Psi\colon\{w\in W\mid X(w)\text{ is smooth}\}
\to \Hspace,
\qquad w \mapsto  H_w.
\]
We call a Hessenberg space $H$ \emph{realizable} if it lies in the image of
$\Psi$, that is, if $H=H_w$ for some smooth $X(w)$.
The map $\Psi$ is not injective in general.
For example, in
type $\dyn C_2$, the distinct elements $s_1s_2$ and $s_2s_1$
have the same image under $\Psi$ (see Example~\ref{example_C2}).

Smooth Schubert varieties admit combinatorial characterizations
in terms of pattern avoidance.
In type $\dyn A$, the criterion of Lakshmibai and Sandhya
\cite{LS90} characterizes smoothness by avoidance of $3412$ and $4231$.
Billey and Postnikov \cite{BilleyPostnikov} extended this approach
to arbitrary finite types using patterns in root subsystems.
Richmond and Slofstra \cite{RS16} gave a geometric description of smooth and rationally smooth Schubert varieties in arbitrary finite types.
In~\cite[Section~5]{Carrell11}, Carrell posed the following problem:
\begin{problem}
	Which $B$-submodules of $\mathfrak{g}/\mathfrak{b}$ occur as the tangent spaces at the identity coset of smooth Schubert varieties in $G/B$?
	Equivalently, which Hessenberg spaces are realizable?
\end{problem}
The question also arises in the comparison between regular semisimple Hessenberg varieties and Lusztig varieties in~\cite[Theorem~1.8]{BHL25}. When $X(w)$ is smooth, the regular semisimple Lusztig variety associated to $w$ and the regular semisimple Hessenberg variety associated to~$H_w$ have isomorphic rational cohomology as graded $W$-representations.
Their graded characters can be computed using the formulas in~\cite{BHLchar,Trinh}.
Determining $\operatorname{im}(\Psi)$ identifies the Hessenberg
spaces to which this comparison applies.
In joint work in preparation~\cite{BHLL_abelian}, we use these formulas
to compute the graded $W$-characters of regular semisimple Hessenberg varieties for certain realizable Hessenberg spaces, and extend these computations to \emph{abelian} Hessenberg spaces of type $C$.

The map $\Psi$ is surjective when $G$ is of type $\dyn A$. Indeed, every $312$-avoiding permutation is smooth, and the assignment $w \mapsto H_w$ restricts to a bijection between $312$-avoiding permutations and Hessenberg spaces \cite[Proposition~3.1]{Haiman} (see also~\cite[Section~1]{AN24_Haiman}). Outside type~$\dyn A$, however, the map $\Psi$ is not surjective in general (see~\cite[Section~5]{BHL25}).

\medskip

The purpose of this paper is to determine the image of $\Psi$ in the remaining classical types. More precisely, in types $\dyn B$, $\dyn C$, and $\dyn D$, we give explicit necessary and sufficient conditions for a Hessenberg space to be realizable. Together with the known result in type $\dyn A$, this yields a classification of realizable Hessenberg spaces in all classical types.

To state our main result, we first introduce some terminology.
For the classical root systems, we use the standard matrix realizations of the corresponding Lie algebras:
\[
\mathfrak{so}_{2n+1} \hookrightarrow \mathfrak{gl}_{2n+1}, \quad
\mathfrak{sp}_{2n} \hookrightarrow \mathfrak{gl}_{2n}, \quad
\mathfrak{so}_{2n} \hookrightarrow \mathfrak{gl}_{2n}.
\]
With compatible choices of $B$ and $T$, the positive roots are:
\begin{equation}\label{eq_positive_roots}
	\begin{split}
		\Phi^+(\dyn B_n) &= \{e_i - e_k \mid 1 \leq i<k \leq n\} \sqcup \{e_i \mid 1 \leq i \leq n\} \sqcup \{e_i + e_k \mid 1 \leq i < k  \leq n\}, \\
		\Phi^+(\dyn C_n) &= \{e_i - e_k \mid 1 \leq i < k \leq n \} \sqcup \{2 e_i \mid 1 \leq i \leq n \} \sqcup \{ e_i + e_k \mid 1 \leq i < k \leq n \}, \\
		\Phi^+(\dyn D_n) &= \{ e_i - e_k \mid 1 \leq i < k \leq n \} \sqcup \{ e_i + e_k \mid 1 \leq i < k \leq n\}.
	\end{split}
\end{equation}
Here, $e_1,\dots,e_n$ form the standard basis of $\operatorname{Lie}(T)^{\ast}$.

For a Hessenberg space $H$, set $\Phi_H^+ = \{ \alpha \in \Phi^+ \mid \mathfrak{g}_{-\alpha} \subset H\}$.
Under the convention~\eqref{eq_positive_roots}, the $i$th column
consists of the roots $e_i-e_k$ and $e_i+e_k$ with $i<k\leq n$,
together with $e_i$ in type $\dyn B_n$ or $2e_i$ in type $\dyn C_n$.
The columns are indexed by $[n]$ in types $\dyn B_n$ and $\dyn C_n$,
and by $[n-1]$ in type $\dyn D_n$.

We call a column \emph{full} if all its roots belong to $\Phi_H^+$.
We define the \emph{index} $\ind(H)$ to be the largest index
of a column that is not full, with $\ind(H)=0$ if every column is full.
Since $\Phi_H^+$ is a lower ideal, every non-full column lies to the left of any full column.

Using the column orders induced by these matrix realizations,
we encode the roots of $\Phi_H^+$ in the first $\ind(H)$ columns
by a function $h_H$, called a \emph{Hessenberg function}.
In types $\dyn B_n$ and~$\dyn C_n$, this is a map
from $[\ind(H)]$ to $[2n]$. In type $\dyn D_n$, let
\[
[2n]^* \colonequals \{1,\ldots,n-1,n^-,n^+, n+1,\ldots,2n-1\}
\]
be a partially ordered set, where $n^-$ and $n^+$ are incomparable, and we set $1 <  \cdots < n-1 < n^{\varepsilon} < n+1 < \cdots < 2n-1$ for $\varepsilon \in \{+,-\}$.
We then regard $h_H$ as a map from $[\ind(H)]$ to $[2n]^*$,
where the values $n^-$ and $n^+$ correspond to the two incomparable roots $e_i-e_n$ and $e_i+e_n$, respectively.
We use the convention $[0]=\varnothing$, so $h_H$ is the
empty function when $\ind(H)=0$.
The precise definitions of these functions and their diagrammatic interpretations are given in Section~\ref{sec:hessenberg-functions}.

\begin{figure}[hbt]
	\centering
	\begin{subfigure}[b]{0.25\textwidth}
		\centering
		\Bdiagram{5}{1,2,3,2,1}
		\caption{A Hessenberg space of index~$4$ in
			$\mathfrak{so}_{11}$, viewed inside $\mathfrak{gl}_{11}$.}\label{fig_B5_example}
	\end{subfigure}~
	\begin{subfigure}[b]{0.25\textwidth}
		\centering
		\Cdiagram{5}{1,2,1,3,1}
		\caption{A Hessenberg space of index $3$ in
			$\mathfrak{sp}_{10}$, viewed inside $\mathfrak{gl}_{10}$.}\label{fig_C5_example}
	\end{subfigure}~
	\begin{subfigure}[b]{0.25\textwidth}
		\centering
		\Ddiagram{5}{2,3,2,2}
		\caption{A Hessenberg space of index $3$ in
			$\mathfrak{so}_{10}$, viewed inside $\mathfrak{gl}_{10}$.}\label{fig_D5_example}
	\end{subfigure}
	\caption{Hessenberg spaces and their indices}\label{fig_indices_BCD}
\end{figure}

	\begin{theorem}\label{thm_main}
		Let $H$ be a Hessenberg space in type $\dyn B$, $\dyn C$, or $\dyn D$, with index $j$, and let $h = h_H$ be its Hessenberg function. Assume
		$n\geq2$ in types $\dyn B_n$ and $\dyn C_n$, and $n\geq4$ in type $\dyn D_n$. The Hessenberg space $H$ is realizable if and only if the following holds:
		\begin{equation*}\tag{$*$}\label{eq:realizability-condition}
			\begin{array}{ll}
				\dyn B_n:& h(j)\leq n\ \text{or}\ j=n-1 
				\\[2pt]
				\dyn C_n:& h(j-1)+h(j)\leq2n,\\[2pt]
				\dyn D_n:& h(j)\leq n^\varepsilon\ \text{for some }\varepsilon\in\{-,+\},
				\ \text{or}\ j=n-2. 
			\end{array}
		\end{equation*}
		Throughout the paper, we set $h(-1)=h(0)=0$.
		In type $\dyn D_n$, inequalities are understood
		in the partial order on $[2n]^*$.
	\end{theorem}

The three Hessenberg spaces in
Figure~\ref{fig_indices_BCD} are realizable. For the type $\dyn B_5$
Hessenberg space in Figure~\ref{fig_B5_example}, the index is
$j=4$ and $h = (2,4,6,6)$.
Although $h(4)=6\not\leq 5$, the Hessenberg space is realizable since $j=4=n-1$.
For the type $\dyn C_5$ Hessenberg space in Figure~\ref{fig_C5_example}, we have the index $j=3$ and $h = (2,4,4)$. It is realizable since $h(j-1)+h(j)  = 4+4 = 8 \leq 10$. Finally, for the type $\dyn D_5$ Hessenberg space in Figure~\ref{fig_D5_example}, we have the index $j=3$ and $h=(3, 5^-, 5^-)$. Since $h(3) \leq 5^{-}$, it is realizable.

Our proof of Theorem~\ref{thm_main} uses \emph{Levi restriction} to establish necessity and explicit constructions of smooth Schubert varieties to establish sufficiency. If $H$ is realizable and $L$ is a Levi subgroup containing $T$, then $H\cap\operatorname{Lie}(L)$ is again realizable (Proposition~\ref{prop:Levi_restriction}). Whenever $H$ violates the condition for its type in Theorem~\ref{thm_main}, we find a Levi subgroup $L$ for which $H\cap\operatorname{Lie}(L)$ is one of the non-realizable Hessenberg spaces of type $\dyn B_3$, $\dyn C_3$, or $\dyn D_4$ in Lemma~\ref{lem:small-rank-obstructions}. It follows that $H$ itself is not realizable.

For sufficiency in type $\dyn C$, we consider containment conditions on isotropic flags and show that they define smooth Schubert varieties with the required tangent space (see Proposition~\ref{prop_type_C}).
In types $\dyn B$ and $\dyn D$, we use Billey--Postnikov (BP) decompositions~\cite[Theorem~6.4]{BilleyPostnikov} and their geometric characterization~\cite{RS16} to construct smooth Schubert varieties explicitly.
BP decompositions provide
factorizations of Weyl group elements that express the corresponding Schubert varieties as locally trivial fiber bundles with Schubert varieties as base and fiber.
We choose these factors explicitly so that the base and fiber are smooth and their tangent weights together give $T_eX(w)=H/\mathfrak b$ (see Propositions~\ref{prop_type_B} and~\ref{prop_type_D}).

\medskip

Richmond and Slofstra \cite{RS17} enumerated smooth and rationally
smooth Schubert varieties in the classical types using staircase
diagrams.
Here we count the distinct Hessenberg spaces in the image of $\Psi$.
Since $\Psi$ need not be injective, several smooth Schubert varieties
may contribute the same realizable Hessenberg space.

In type $\dyn A_n$, every Hessenberg space is realizable, and
their number is $\RR{A}(n)=\Cat_{n+1}$, the $(n+1)$st \emph{Catalan number}.
Using Theorem~\ref{thm_main}, we express the corresponding numbers
in the remaining classical types in terms of Catalan numbers.
The first few values are listed in Table~\ref{table_enumeration}.
Note that the sequences for $\RR{B}$ and $\RR{C}$ appear in the OEIS~\cite{OEIS}.
\begin{theorem}\label{thm:enumeration}
	The numbers $\RR{X}(n)$ of realizable Hessenberg spaces of type $\dyn X_n$ are
	\begin{align*}
		\RR{B}(n)&=2(\Cat_{n+1}-\Cat_{n}) &&(n\geq2),\\
		\RR{C}(n)&=\Cat_{n+1}+\Cat_{n}-1 &&(n\geq2),\\
		\RR{D}(n)&=4\Cat_{n+1}-10\Cat_{n}+4\Cat_{n-1} &&(n\geq4).
	\end{align*}
\end{theorem}

Finally, for each exceptional type, we have determined the complete
list of realizable Hessenberg spaces by a finite computation.
The lists are available on the accompanying GitHub page,
and the corresponding counts are given in
Table~\ref{table_enumeration}.  For an exceptional type $\dyn X$, let $\RR{X}$ denote the
number of realizable Hessenberg spaces of that type.
Moreover, an interactive tool for exploring the realizability criteria is
available at
\begin{center}
	\url{https://eunjeonglee-math.github.io/Hess_realizable/}
\end{center}

\begin{table}[tb!]
	\begin{tabular}{c|rrrrrr|c}
		\toprule
		$n$ & $1$ & $2$ & $3$ & $4$ & $5$ & $6$ & OEIS\\
		\midrule
		$\RR{B}(n)$ & --- & $6$ & $18$ & $56$ & $180$ & $594$ & \href{https://oeis.org/A071721}{A071721}\\
		$\RR{C}(n)$ & --- & $6$ & $18$ & $55$ & $173$ & $560$ &
		\href{https://oeis.org/A000778}{A000778}
		\\
		$\RR{D}(n)$ & --- & --- & --- & $48$ & $164$ & $564$ & ---\\
		\bottomrule
	\end{tabular} \\[1em]
	\begin{tabular}{c@{\qquad}rrrrr}
		\toprule
		$\dyn X$ & $\dyn E_6$ & $\dyn E_7$ & $\dyn E_8$ & $\dyn F_4$ & $\dyn G_2$ \\
		\midrule
		$\RR{X}$ & $613$ & $2248$ & $8186$ & $59$ & $6$  \\
		\bottomrule
	\end{tabular}
	\caption{Enumeration of realizable Hessenberg spaces}\label{table_enumeration}
\end{table}

This paper is organized as follows. Section~\ref{sec_prelim} reviews smoothness criteria,
Billey--Postnikov decompositions, and our conventions for
Hessenberg spaces. Section~\ref{sec_reduction} establishes Levi
restriction and the splitting of positive roots appearing in the tangent space of a smooth Schubert variety under smooth BP
decompositions, and proves the necessary conditions.
Section~\ref{sec_type_A} recalls type $\dyn A$ representatives and
gives a criterion for constructing smooth BP decompositions.
Sections~\ref{sec_type_C},~\ref{sec_type_B}, and
\ref{sec_type_D} prove sufficiency in types~$\dyn C$, $\dyn B$,
and $\dyn D$, respectively. Finally,
Section~\ref{sec_enumeration} proves Theorem~\ref{thm:enumeration}.

\subsection*{Acknowledgments}
The authors are grateful to Patrick Brosnan for many stimulating discussions arising from their past and ongoing research collaborations on Lusztig varieties, Hessenberg characters, and cohomology of regular semisimple abelian Hessenberg varieties.

J.~Hong was supported by the Institute for Basic Science IBS-R032-D1.
D.~Lee was supported by the KIAS Individual Grant (HP109201).
E.~Lee was supported by the National Research Foundation of Korea (NRF) grant funded by the Korea government (MSIT) (No.\ RS-2026-25490065).

All authors contributed equally to this work.

\section{Preliminaries}\label{sec_prelim}

We recall the conventions and smoothness results.
We use the root labeling in~\cite{Humphreys}, shown in
Table~\ref{table_Dynkin}.
For the positive roots in~\eqref{eq_positive_roots}, the simple roots are
$\alpha_i=e_i-e_{i+1}$ for $1\leq i<n$, and
\[
\alpha_n=
\begin{cases}
	e_n,&\dyn B_n,\\
	2e_n,&\dyn C_n,\\
	e_{n-1}+e_n,&\dyn D_n.
\end{cases}
\]
Write $s_\alpha$ for the reflection corresponding to $\alpha$
and $s_i=s_{\alpha_i}$, $1 \leq i \leq n$, for simple reflections.

Let $\ell$ and $\leq$ denote Coxeter length and Bruhat order.
The Bruhat decomposition gives
\[
X(w)=\bigsqcup_{x\leq w}BxB/B,
\qquad BxB/B\cong\mathbb A^{\ell(x)}.
\]
In particular, $xB/B\in X(w)$ if and only if $x\leq w$.
Put
\[
\mathsf P_w(t)=\sum_{x\leq w}t^{\ell(x)},
\qquad
\Phi(w)=\{\alpha\in\Phi^+\mid s_\alpha\leq w\}.
\]
Here, $\mathsf P_w(t)$ is the Poincar\'e polynomial of $X(w)$
with $\deg(t)=2$.

For positive roots, write $\alpha\preceq\beta$ if
$\beta-\alpha$ is a nonnegative integral combination of
simple roots. A subset $D\subseteq\Phi^+$ is a
\emph{lower root ideal} if $\beta\in D$ and
$\alpha\preceq\beta$ imply $\alpha\in D$.
The assignment $H\mapsto\Phi_H^+$ is a bijection between
Hessenberg spaces and lower root ideals, with inverse
\[
D\mapsto \mathfrak b\oplus
\bigoplus_{\alpha\in D}\mathfrak g_{-\alpha}.
\]
We call a lower root ideal \emph{realizable} if its corresponding
Hessenberg space is realizable.

For arbitrary $w\in W$, set
\[
H_w=\mathfrak b\oplus
\bigoplus_{\alpha\in\Phi(w)}\mathfrak g_{-\alpha}.
\]
This extends the definition for smooth $X(w)$ in the
introduction, but $H_w$ need not be $B$-stable for arbitrary $w$.
Note that for smooth $X(w)$ this agrees with~\cite[Definition~5.3 and Lemma~5.4]{BHL25}. For singular $X(w)$, our definition uses the reflection set alone.

\begin{theorem}[see {\cite{Carrell11}}]\label{thm_Carrell_smooth}
	If $X(w)$ is smooth, then we get
	\[
	T_eX(w)=H_w/\mathfrak b
	=\bigoplus_{\alpha\in\Phi(w)}\mathfrak g_{-\alpha}
	\subseteq\mathfrak g/\mathfrak b.
	\]
	Suppose further that $G$ has no factor of type $\dyn G_2$.
	Then $X(w)$ is smooth if and only if $\mathsf P_w(t)$ is
	palindromic and $\Phi(w)$ is a lower root ideal.
\end{theorem}

\begin{table}[t]
	\begin{center}
		\begin{tabular}{c|l  }
			\toprule
			$\Phi$ & Dynkin diagram \\
			\midrule
			$\dyn A_n$ $(n \geq 1)$ &
			\begin{tikzpicture}[scale=.5, baseline=-.5ex]
				\tikzset{every node/.style={scale=0.7}}
				\node[Dnode, label={below:$1$}] (1) {};
				\node[Dnode, label={below:$2$}] (2) [right = of 1] {};
				\node[Dnode, label={below:$3$}] (3) [right = of 2] {};
				\node[Dnode, label={below:$n-1$}] (4) [right =of 3] {};
				\node[Dnode, label={below:$n$}] (5) [right =of 4] {};			
				
				\draw (1)--(2)--(3)
				(4)--(5);
				\draw[dotted] (3)--(4);
			\end{tikzpicture}  \\ 			
			$\dyn B_n$ $(n \geq 2)$ &
			\begin{tikzpicture}[scale=.5, baseline=-.5ex]
				\tikzset{every node/.style={scale=0.7}}
				
				\node[Dnode, label={below:$1$}] (1) {};
				\node[Dnode, label={below:$2$}] (2) [right = of 1] {};
				\node[Dnode, label={below:$n-2$}] (3) [right = of 2] {};
				\node[Dnode, label={below:$n-1$}] (4) [right =of 3] {};
				\node[Dnode, label={below:$n$}] (5) [right =of 4] {};
				
				\draw (1)--(2)
				(3)--(4);
				\draw [dotted] (2)--(3);
				\draw[double line] (4)--(5);
			\end{tikzpicture}  \\ 			
			$\dyn C_n$ $(n \geq 2)$ &
			\begin{tikzpicture}[scale=.5, baseline=-.5ex]
				\tikzset{every node/.style={scale=0.7}}
				
				\node[Dnode, label={below:$1$}] (1) {};
				\node[Dnode, label={below:$2$}] (2) [right = of 1] {};
				\node[Dnode, label={below:$n-2$}] (3) [right = of 2] {};
				\node[Dnode, label={below:$n-1$}] (4) [right =of 3] {};
				\node[Dnode, label={below:$n$}] (5) [right =of 4] {};
				
				\draw (1)--(2)
				(3)--(4);
				\draw [dotted] (2)--(3);
				\draw[double line] (5)--(4);
			\end{tikzpicture}  \\
			
			$\dyn D_n$ $(n \geq 4)$ &
			\begin{tikzpicture}[scale=.5, baseline=-.5ex]
				\tikzset{every node/.style={scale=0.7}}
				
				\node[Dnode, label={below:$1$}] (1) {};
				\node[Dnode, label={below:$2$}] (2) [right = of 1] {};
				\node[Dnode, label={below:$n-3$}] (3) [right = of 2] {};
				\node[Dnode, label={below:$n-2$}] (4) [right =of 3] {};			
				
				\node[Dnode, label={right:$n-1$}] (5) [above right= 0.3cm and 1cm of 4] {};
				\node[Dnode, label={right:$n$}] (6) [below right= 0.3cm and 1cm of 4] {};
				
				\draw(1)--(2)
				(3)--(4)--(5)
				(4)--(6);
				\draw[dotted] (2)--(3);
			\end{tikzpicture} \\
			\bottomrule
		\end{tabular}
	\end{center}
	\caption{Dynkin diagrams of classical types}\label{table_Dynkin}
\end{table}

\begin{corollary}[{see \cite[Corollary~4]{Carrell11}}]
	\label{cor_inverse}
	For every $w\in W$, one has
	$\Phi(w)=\Phi(w^{-1})$ and $H_w=H_{w^{-1}}$.
	Moreover, $X(w)$ is smooth
	if and only if $X(w^{-1})$ is smooth.
\end{corollary}
\begin{proof}
	Since $x \leq w$ if and only if $x^{-1} \leq w^{-1}$, we obtain
	\[
	\Phi(w^{-1}) = \{ \alpha \in \Phi^+ \mid s_{\alpha} \leq w^{-1} \}
	= \{\alpha \in \Phi^+ \mid s_{\alpha} \leq w \}  = \Phi(w).
	\]
	Here, we use the fact that $s_\alpha^{-1}=s_\alpha$ holds for every root $\alpha$.
	Therefore, we have $H_w = H_{w^{-1}}$.
	Inversion is a length-preserving isomorphism
	$[e,w]\xrightarrow{\sim}[e,w^{-1}]$ of Bruhat intervals, and hence
	$\mathsf{P}_w(t) = \mathsf{P}_{w^{-1}}(t)$. The result follows from Theorem~\ref{thm_Carrell_smooth}. For $\dyn G_2$, one can check it directly (cf.~\cite[Section~6]{Kumar96}).
\end{proof}

\begin{example}\label{example_C2}
	Let $G$ be of type $\dyn C_2$, with $\alpha_2$ the long simple
	root. Its Weyl group has eight elements. For each $w\in W$,
	Table~\ref{table_C2_example} records whether $X(w)$ is smooth,
	whether $\mathsf P_w(t)$ is palindromic, and the set $\Phi(w)$.
	\begin{table}[htb]
		\centering
		\begin{tabular}{l|c c l}
			\toprule
			$w$ & Is $\mathsf P_w(t)$ palindromic? & Is $X(w)$ smooth? & $\Phi(w)$ \\ \midrule
			$e$ & yes & yes & $\varnothing$ \\
			$s_1$ & yes & yes & $\{\alpha_1\}$ \\
			$s_2$ & yes & yes & $\{\alpha_2\}$ \\
			$s_1s_2$ & yes & yes & $\{\alpha_1,\alpha_2\}$ \\
			$s_2s_1$ & yes & yes & $\{\alpha_1,\alpha_2\}$ \\
			$s_1s_2s_1$ & yes & no &
			$\{\alpha_1,\alpha_2,2\alpha_1+\alpha_2\}$ \\
			$s_2s_1s_2$ & yes & yes &
			$\{\alpha_1,\alpha_2,\alpha_1+\alpha_2\}$ \\
			$w_0$ & yes & yes & $\Phi^+$ \\
			\bottomrule
		\end{tabular}
		\caption{The smoothness of $X(w)$ for $w \in W$ when $G$ is of type $\dyn C_2$}
		\label{table_C2_example}
	\end{table}
	The distinct elements
	$s_1s_2$ and $s_2s_1$ are smooth and have the same reflection
	set $\{\alpha_1,\alpha_2\}$. Hence the map $\Psi$ is not injective.
	In contrast, for $w=s_1s_2s_1$,
	\[
	\mathsf P_w(t)=1+2t+2t^2+t^3,
	\qquad
	\Phi(w)=\{\alpha_1,\alpha_2,2\alpha_1+\alpha_2\}.
	\]
	Although $\mathsf P_w(t)$ is palindromic, $\Phi(w)$ is not
	a lower root ideal. It contains $2\alpha_1+\alpha_2$ but
	not the smaller root $\alpha_1+\alpha_2$.
	Thus $X(w)$ is singular.	
\end{example}

\subsection{Smooth Billey--Postnikov decompositions}

Let $S$ be the set of simple reflections.
For $K\subseteq S$, let $W_K$ be the standard parabolic
subgroup of $W$, $P_K\supseteq B$ the corresponding parabolic
subgroup of $G$, and $W^K$ the minimal length representatives of $W/W_K$.
Write $w_{0,K}$ for the longest element of $W_K$ and
$w_0=w_{0,S}$.
For $v\in W^K$, put
\[
X^K(v)=\overline{BvP_K/P_K}\subseteq G/P_K.
\]
Denote by $\Phi_K^+$ the positive root system generated
by the simple roots indexed by $K$.
Every $w\in W$ has a unique parabolic decomposition
$w=vu$ for $v\in W^K$ and $u\in W_K$ with $\ell(w)=\ell(v)+\ell(u)$.

Define the \emph{support} and \emph{descent sets} by
\[
\begin{aligned}
	S(w)&=\{s\in S\mid s\leq w\},\\
	D_{\sfL}(w)&=\{s\in S\mid\ell(sw)<\ell(w)\},\\
	D_{\sfR}(w)&=\{s\in S\mid\ell(ws)<\ell(w)\}.
\end{aligned}
\]
Note that the support $S(w)$ is the set of simple reflections occurring
in any reduced expression for $w$.

We use the following equivalent definition of a
Billey--Postnikov decomposition: a parabolic decomposition
$w=vu$ with respect to $K$ is a \emph{BP decomposition} if
\begin{equation}\label{eq_def_of_BP}
	S(v)\cap K\subseteq D_{\sfL}(u).
\end{equation}

\begin{theorem}[{see~\cite[Theorem~3.3 and Proposition~4.2]{RS16}}]
	\label{thm:BP-criterion}
	A parabolic decomposition $w=vu$ with respect to $K$ is a BP decomposition
	if and only if the projection
	\[
	X(w) \to X^K(v)
	\]
	induced by the natural projection $G/B \to G/P_K$ is a Zariski-locally trivial bundle with fiber $X(u)$.
	For a BP decomposition, $X(w)$ is smooth if and only if
	both $X(u)$ and $X^K(v)$ are smooth.
	In that case, the projection is smooth.
\end{theorem}

We call a BP decomposition $w = vu$ \emph{smooth} if both
$X(u)$ and $X^K(v)$ are smooth.
For $v\in W^K$, define
\[
\Phi^K(v)=
\{\alpha\in\Phi^+\setminus\Phi_K^+
\mid \overline{s_\alpha}^{\,K}\leq v\},
\]
where the bar denotes
the minimal representative of $s_\alpha W_K$.
If $X^K(v)$ is smooth, its tangent weights at $eP_K$
are $-\Phi^K(v)$.

We call a vertex of a Dynkin diagram a \textit{leaf} if it is adjacent to at most one other vertex. Indeed, isolated vertices are leaves.

\begin{theorem}[{see~\cite[Theorem~5.1]{RS16} and the references therein}]
	\label{thm:leaf_BP}
	Suppose that $X(w)$ is smooth and
	$|S(w)|\geq2$.
	After replacing $w$ by $w^{-1}$ if necessary, there exists a leaf $s$ of the Dynkin diagram induced by $S(w)$ such that $w$ admits
	a smooth BP decomposition $w=vu$ with respect to
	$K=S(w)\setminus\{s\}$.
\end{theorem}

\begin{theorem}[{see \cite[Theorem~3.8]{RS16}}]
	\label{thm_RS_leaf}
	Let $G$ be a simple algebraic group of classical type, with Weyl group $W$ and set of simple reflections $S$.
	Let $s\in S$ be a leaf of the Dynkin diagram of $G$, and put $K=S\setminus\{s\}$.
	Suppose that $v\in W^K$ and $S(v)=S$.
	Then $X^K(v)$ is smooth if and only if
	$v=w_0w_{0,K}$ or one of the following holds:
	\[
	\begin{array}{lll}
		\dyn B_n:&s=s_n,&v=s_1s_2\cdots s_n,\\[2pt]
		\dyn C_n:&s=s_1,&
		v=s_k s_{k+1}\cdots s_n s_{n-1}\cdots s_1,
		\quad 2\leq k\leq n.
	\end{array}
	\]
	For proper support \textup{(}i.e. when $S(v)\subsetneq S$\textup{)}, the same statement applies to
	the corresponding root subsystem, provided that the omitted
	node is a leaf of its Dynkin diagram.
\end{theorem}

\subsection{Hessenberg spaces and functions}\label{sec:hessenberg-functions}
In this subsection, we define Hessenberg functions for classical types $\dyn B$, $\dyn C$, and $\dyn D$.
Recall from the introduction that the index $\ind(H)$ of $H$ is
the largest index of a column that is not full, with $\ind(H)=0$ if every column is full.
We use the positive root convention in~\eqref{eq_positive_roots}.

\subsubsection{\texorpdfstring{Type $\dyn B$}{Type B}}
In type $\dyn B_n$, the positive roots in the $i$th column of
the embedded diagram occur in the following order:
\[
e_i-e_{i+1},\ldots,e_i-e_n,e_i,
e_i+e_n,\ldots,e_i+e_{i+1}.
\]
For a Hessenberg space $H$ in type $\dyn B_n$ with index $j$, define its Hessenberg function $h_H \colon [j] \to [2n]$ by
\[
h_H(i) \colonequals i + \# \{\alpha \in \Phi_H^+ \mid \alpha \text{ is in the $i$th column}\}.
\]
Each column has at most $2(n-i)+1$ entries, so $i\leq h_H(i)\leq2n-i+1$.

For the Hessenberg space $H$ in Figure~\ref{fig_B5_example},
the roots in $\Phi_H^+$ are arranged as follows:
\[
\begin{array}{ccccc}
	e_1 - e_2 & & & & \\
	& e_2 - e_3 & & & \\
	& e_2 - e_4	& e_3 - e_4 & & \\
	&	& e_3 - e_5 & e_4 - e_5 \\
	& 	& e_3 & e_4 & e_5 \\
\end{array}
\]
It has index $4$ and we have $h_H = (1+1, 2+2, 3+3, 4+2) = (2,4,6,6)$.

\subsubsection{\texorpdfstring{Type $\dyn C$}{Type C}}
In type $\dyn C_n$, the positive roots in the $i$th column of
the embedded diagram occur in the following order:
\begin{equation}\label{eq_ith_column_typeC}
	e_i-e_{i+1},\ldots,e_i-e_n,
	e_i+e_n,\ldots,e_i+e_{i+1},2e_i.
\end{equation}
For a Hessenberg space $H$ in type $\dyn C_n$ with index $j$, define a Hessenberg function $h_H \colon [j] \to [2n]$ by
\[
h_H(i) \colonequals i + \# \{\alpha \in \Phi_H^+ \mid \alpha \text{ is in the $i$th column}\}.
\]
In particular, $h_H(i) \leq 2n-i +1$ for each $i$.

For the Hessenberg space $H$ in Figure~\ref{fig_C5_example},
the roots in $\Phi_H^+$ are arranged as follows:
\[
\begin{array}{ccccc}
	e_1 - e_2 & &&& \\
	&	e_2-e_3 &&& \\
	& e_2-e_4 & e_3-e_4& & \\
	&&& e_4-e_5 \\
	&&& e_4+e_5 & 2e_5 \\
	&&& 2e_4
\end{array}
\]
It has index $3$ and we have $h_H = (1+1, 2+2, 3+1) = (2,4,4)$.

\subsubsection{\texorpdfstring{Type $\dyn D$}{Type D}}\label{subsection_Hess_ftn_type_D}
In type $\dyn D_n$, the positive roots in the $i$th column of
the embedded diagram are arranged as follows:
\[
e_i-e_{i+1},\ldots,e_i-e_{n-1},
e_i-e_n,e_i+e_n,
e_i+e_{n-1},\ldots,e_i+e_{i+1}.
\]
The two middle roots $\{e_i-e_n,e_i+e_n\}$ are incomparable.
We therefore use the partially ordered set $[2n]^* = \{1,\ldots,n-1,n^-,n^+,n+1,\ldots,2n-1\}$:
\[
\begin{tikzcd}[column sep = 0.4em, row sep=0.2em]
	&&& n^- \arrow[rd, sloped, draw=none, "<" description] \\
	1 \arrow[r, draw=none, "<" description] & \cdots \arrow[r, draw=none, "<" description]  & n-1 \arrow[ru, sloped, draw=none, "<" description] \arrow[rd, sloped, draw=none, "<" description] && n+1 \arrow[r, draw=none, "<" description] & \cdots\arrow[r, draw=none, "<" description]  & 2n-1 \\
	&&& n^+ \arrow[ru, sloped, draw=none, "<" description]
\end{tikzcd}
\]
For a Hessenberg space $H$ in type $\dyn D_n$ with index $j$, define a Hessenberg function $h_H \colon [j] \to [2n]^*$ as follows. If neither $e_i-e_n$ nor $e_i+e_n$ belongs to $\Phi_H^+$, or both belong to $\Phi_H^+$, set
\[
h_H(i) \colonequals  i + \# \{\alpha \in \Phi_H^+ \mid \alpha \text{ is in the $i$th column}\}.
\]
Set $h_H(i)=n^-$ when $e_i-e_n$ alone is present, and $h_H(i)=n^+$
when $e_i+e_n$ alone is present.

For the Hessenberg space $H$ in Figure~\ref{fig_D5_example},
the roots in $\Phi_H^+$ are arranged as follows:
\[
\begin{array}{cccc}
	e_1 - e_2 &&& \\
	e_1 - e_3 & e_2 - e_3 && \\
	& e_2 - e_4 & e_3 - e_4 & \\
	& e_2 - e_5 & e_3 - e_5 & e_4 - e_5 \\
	&&& e_4 + e_5
\end{array}
\]
For the first column, neither $e_1-e_n$ nor $e_1+e_n$ belongs to $\Phi_H^+$, whereas for the fourth column, both $e_4-e_n$ and $e_4+e_n$ belong to $\Phi_H^+$.
Hence, $h_H(1) = 1+ 2 = 3$. For the second and third columns, exactly one of the two roots is present, namely $e_i-e_n$, so $h_H(2) = h_H(3) = 5^-$. It has index $3$ and we get $h_H = (3, 5^-, 5^-)$.

\begin{remark}\label{rmk_increasing}
	Let $H$ be a Hessenberg space in type $\dyn{B}$, $\dyn{C}$, or $\dyn{D}$ with index $j$. Since $\Phi_H^+$ is a lower root ideal,
	the Hessenberg function $h_H$ is weakly increasing:
	\[
	h_H(i)\leq h_H(i+1)\qquad(1\leq i<j),
	\]
	with the partial order used in type $\dyn D$.
	Indeed, for $i<j$ and any root $\beta\ne\alpha_i$ in column $i$ of~$\Phi_H^+$, the root $\beta-\alpha_i$ lies in column $i+1$ in the same row as $\beta$ and belongs to $\Phi_H^+$ by the lower ideal property.
	In type $\dyn D$, this applies separately to $e_i-e_n$ and $e_i+e_n$.
\end{remark}

\section{Levi restrictions and necessary conditions}
\label{sec_reduction}\label{sec_BP_for_H}
In this section, we prove the necessity of Theorem~\ref{thm_main} by restriction
to Levi subgroups (see Proposition~\ref{prop:necessity}). Throughout this section, write
$h=h_H$ and $j=\ind(H)$.

\subsection{Levi restrictions}
For $K\subseteq S$, use the notation $P_K$, $W_K$, and
$\Phi_K^+$ from Section~\ref{sec_prelim}.
Let $L_K\supseteq T$ be the standard Levi subgroup of $P_K$,
put $B_K=B\cap L_K$, and write $\mathfrak l_K=\Lie(L_K)$.
The \emph{restriction} of $H$ to $L_K$ is the Hessenberg space
\[
H\cap\mathfrak l_K
=\Lie(B_K)\oplus\bigoplus_{\alpha\in \Phi_H^+ \cap\Phi_K^+}
\mathfrak g_{-\alpha}.
\]

Recall from~\cite[Lemma~4.1]{RS16} that for $w\in W$,  the intersection $[e,w]\cap W_K$ has a unique maximal element with respect to Bruhat order. We set
\[
m_K(w) \colonequals \max \left( [e,w] \cap W_K \right).
\]

\begin{proposition}\label{prop:Levi_restriction}
	Let $\lambda\colon\C^\ast\to T$ be a cocharacter, and let $L=Z_G(\lambda(\C^\ast))$, $B_L = B\cap L$, and $\mathfrak l = \Lie(L)$.
	If $H=H_w$, where $X(w)$ is smooth, then
	$H\cap\mathfrak l$ is realizable in $L$ with respect to $B_L$. The corresponding
	lower root ideal is
	\[
	\Phi(w)\cap\Phi_L^+,
	\]
	where  $\Phi_L^+=\Phi(L,T)\cap\Phi^+$.
	If $L=L_K$ is a standard Levi subgroup for $K\subseteq S$,
	then a smooth representative of this restriction is $m_K(w)$,
	and $\Phi(m_K(w))=\Phi(w)\cap\Phi_K^+$.
\end{proposition}

\begin{proof}
	Put $T_0=\lambda(\C^\ast)$.
	By \cite[Section~4.1, Theorem~10]{BilleyBraden03},
	the connected components of $(G/B)^{T_0}$ are indexed by
	$W_L\backslash W$, where $W_L=N_L(T)/T$,
	and the component containing $eB$ is $L/B_L$.
	Since there are finitely many components,
	each component is open and closed.
	
	Since $X(w)$ is smooth, its fixed locus $X(w)^{T_0}$ is smooth.
	Consequently,
	\[
	Z \colonequals X(w)\cap(L/B_L) = X(w)^{T_0}\cap(L/B_L)
	\]
	is open and closed in $X(w)^{T_0}$, and hence is smooth.
	
	Moreover, $Z$ is closed and $B_L$-stable in $L/B_L$, so it is a finite union of Schubert varieties. Each irreducible component therefore contains the identity coset. Since $Z$ is smooth, its irreducible components are disjoint. Hence $Z$ has only one irreducible component and is  a Schubert variety. 	
	At the identity coset, its tangent space is
	\[
	T_eZ=(T_eX(w))^{T_0}
	=\bigoplus_{\alpha\in\Phi(w)\cap\Phi_L^+}
	\mathfrak g_{-\alpha}.
	\]
	Hence $Z$ realizes $H\cap\mathfrak l$.
	
	Finally, suppose that $L=L_K$ is standard.
	The $T$-fixed points of $Z$ are $[e,w]\cap W_K$,
	whose unique maximum is $m_K(w)$.
	Therefore $Z=X_{L_K}(m_K(w))$, and the result follows.
\end{proof}

\begin{corollary}\label{cor:coordinate_restriction}
	Suppose that $\Phi$ is of type
	$\dyn B_n$, $\dyn C_n$, or $\dyn D_n$.
	For $A\subseteq[n]$, let
	\[
	\Phi_A=\Phi\cap
	\operatorname{span}_{\mathbb R}
	\{e_a\mid a\in A\}.
	\]
	If $\Phi_H^+$ is realizable, then
	$\Phi_H^+\cap\Phi_A$
	is realizable in the root subsystem $\Phi_A$
	with the inherited positive roots.
\end{corollary}

\begin{proof}
	Let $\varepsilon_1,\ldots,\varepsilon_n$ be the basis of $\operatorname{Lie}(T)$ dual to $e_1,\ldots,e_n$.
	In each of the three types, we have $2\varepsilon_i =(e_i-e_j)^\vee+(e_i+e_j)^\vee$ for $j \neq i$.
	Thus $2\varepsilon_i$ belongs to the coroot lattice $Q^\vee\subseteq X_*(T)$.
	
	Define a cocharacter $\lambda_A\in X_*(T)$ by $\lambda_A = 2\sum_{i\notin A}i \, \varepsilon_i$.
	Then we get
	\[
	\langle e_i,\lambda_A\rangle
	=\begin{cases}
		0, &i\in A,\\
		2i, &i\notin A.
	\end{cases}
	\]
	Since the nonzero values are positive and pairwise distinct, the description of the roots in~\eqref{eq_positive_roots} gives
	\[
	\{\alpha\in\Phi \mid \langle\alpha,\lambda_A\rangle=0\} =\Phi_A.
	\]
	Consequently, the Levi subgroup $L_A=Z_G(\lambda_A(\mathbb C^*))$ has positive root system $\Phi_{L_A}^+=\Phi_A\cap\Phi^+$.
	By Proposition~\ref{prop:Levi_restriction}, $\Phi_H^+\cap\Phi_{L_A}^+$ is realizable, as desired.
\end{proof}

\subsection{Small-rank obstructions}
Let $K \subseteq S$.
Recall from Section~\ref{sec_prelim} that for $v\in W^K$, we set
\[
\Phi^K(v)=\{\alpha\in\Phi^+\setminus\Phi_K^+
\mid\overline{s_\alpha}^{\,K}\leq v\}.
\]

\begin{proposition}\label{prop:BP_restriction}
	If $w=vu$, with $v\in W^K$ and $u\in W_K$, is a smooth BP decomposition,
	then
	\begin{equation}\label{eq:BP-root-splitting}
		\Phi(w)=\Phi(u)\sqcup\Phi^K(v).
	\end{equation}
	If, in addition, $R=S(v)$ and $v=w_{0,R} \, w_{0,R\cap K}$, then
	$\Phi_R^+\subseteq\Phi(w)$.
	In particular, if $R=S(w)$, then $w=w_{0,R}$.
\end{proposition}
\begin{proof}
	By \cite[Theorem~3.3]{RS16}, the BP projection is smooth and gives  a $T$-equivariant exact sequence
	\[
	0\longrightarrow T_eX(u)\longrightarrow T_eX(w)
	\longrightarrow T_{eP_K}X^K(v)\longrightarrow0.
	\]
	The first and last weight sets lie inside and outside
	$-\Phi_K^+$, respectively. Hence, we obtain~\eqref{eq:BP-root-splitting}.
	
	For the remaining assertion, the BP criterion gives
	$R\cap K\subseteq D_{\sfL}(u)$, so there exists $u'$ such that
	$u=w_{0,R\cap K} \, u'$ length additively. Therefore, we get
	\[
	w = v u = (w_{0,R} \, w_{0,R\cap K}) (w_{0,R\cap K} \, u') = w_{0,R} \, u'
	\]
	length additively, which implies
	$w_{0,R}\leq w$ and $\Phi_R^+\subseteq\Phi(w)$.
	If $R=S(w)$, then $w\in W_R$, so we further obtain $w\leq w_{0,R}$.
	Consequently, $w=w_{0,R}$.
\end{proof}

\begin{figure}
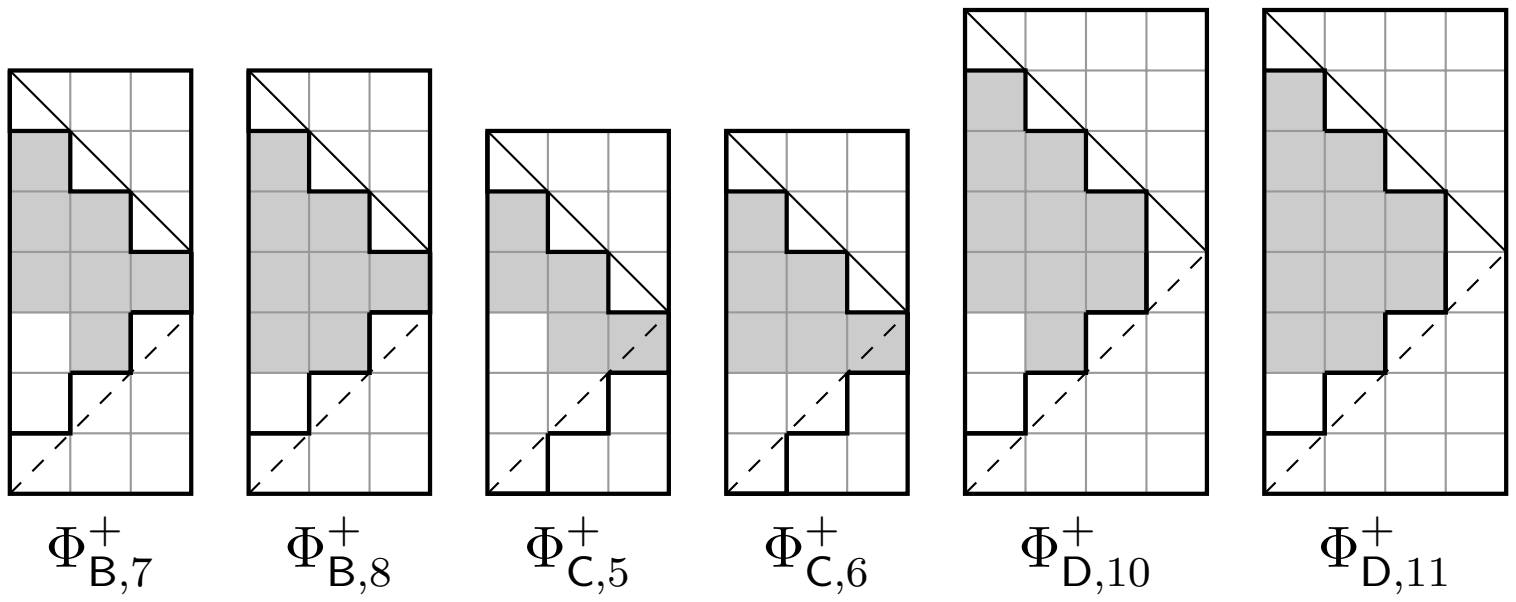

	\begin{tabular}{cccccc}
		\Bdiagram{3}{3,3,1} & \Bdiagram{3}{4,3,1} &
		\Cdiagram{3}{2,2,1} & \Cdiagram{3}{3,2,1} &
		\Ddiagram{4}{4,4,2} & \Ddiagram{4}{5,4,2}
		\\
		$\Phi^+_{\dyn B,7}$ & $\Phi^+_{\dyn B, 8}$
		& $\Phi^+_{\dyn C, 5}$ & $\Phi^+_{\dyn C, 6}$
		& $\Phi^+_{\dyn D, 10}$ & $\Phi^+_{\dyn D, 11}$
	\end{tabular}
	\caption{The six nonrealizable lower root ideals in Lemma~\ref{lem:small-rank-obstructions}.}
	\label{fig:small-rank-obstructions}
\end{figure}

\begin{lemma}[{cf.~\cite[Example~5.6]{BHL25} for type $\dyn C_3$;~\cite[Proposition~7.10]{Kumar96} for the codimension-one cases}]
	\label{lem:small-rank-obstructions}
	The following lower root ideals are not realizable \textup{(}see Figure~\ref{fig:small-rank-obstructions}\textup{):}
	\begin{enumerate}
		\item In type~$\dyn B_3$, lower root ideals of cardinality $7$ or $8$:
		\[
		\Phi^{+}_{\dyn B, 7} = \Phi^+(\dyn B_3) \setminus \{e_1+e_2, e_1+e_3\}, \qquad
		\Phi^+_{\dyn B, 8} = \Phi^+(\dyn B_3) \setminus \{e_1+e_2\}.
		\]
		\item In type~$\dyn C_3$, lower root ideals:
		\begin{align*}
			\Phi^+_{\dyn C, 5}&=\{e_1-e_2,e_1-e_3,e_2-e_3,e_2+e_3,2e_3\},\\
			\Phi^+_{\dyn C, 6}&= \Phi^+_{\dyn C, 5} \cup\{e_1+e_3\}.
		\end{align*}
		\item In type~$\dyn D_4$, lower root ideals of cardinality $10$ or $11$:
		\[
		\Phi^+_{\dyn D, 10} = \Phi^+(\dyn D_4)\setminus \{e_1+e_2, e_1+e_3\}, \qquad
		\Phi^+_{\dyn D, 11} = \Phi^+(\dyn D_4)\setminus \{e_1+e_2\}.
		\]
	\end{enumerate}
\end{lemma}

\begin{proof}
	Let $\Phi^+_H$ be one of the lower root ideals in (1)--(3). Suppose that $\Phi_H^+$ is realized by a smooth Schubert variety
	$X(w)$. Then
	\[
	\Phi(w)=\Phi_H^+,\qquad \ell(w)=\dim X(w)=|\Phi_H^+|  .
	\]
	Note that $w \not=w_0$ because $|\Phi^+_H| <\ell(w_0)$. Furthermore, $\Phi^+_H$ contains every simple root, so that we have $S(w)=S$.   By Theorem~\ref{thm:leaf_BP}, we may replace $w$ by $w^{-1}$ and choose
	a smooth BP decomposition $w=vu$ with respect to
	$K=S\setminus\{s\}$, where $s$ is a leaf of the Dynkin diagram.
	This replacement preserves $\Phi(w)$ by
	Corollary~\ref{cor_inverse}.
	
	Since $K$ is a maximal proper subset of $S$,  the support $S(v)$ is connected and contains~$s$.
	By Proposition~\ref{prop:BP_restriction}, we may assume that $v$ is not $w_0w_{0,K}$, a maximal element in $W^K$.   Theorem~\ref{thm_RS_leaf} describes possible candidates for $v$. We will use it to get a contradiction.

	\medskip
	(1) Type $\dyn B_3$.
	There are two possible leaves $s_1$ and $s_3$.
	
	If $s=s_1$, then $W_K$ has type $\dyn B_2$, so $\ell(u)\leq4$.
	Theorem~\ref{thm_RS_leaf} shows that $v$ is a maximal element in $W^K$ or $S(v)$ is proper.
	The preceding observation excludes the first  possibility, and  $S(v)$ is contained in $\{s_1,s_2\}$.
	The longest representative of the corresponding
	$\dyn A_2/\dyn A_1$ quotient has length $2$, so
	\[
	\ell(w)=\ell(v)+\ell(u)\leq2+4=6.
	\]
	
	If $s=s_3$, then $W_K$ has type $\dyn A_2$, so $\ell(u)\leq3$.
	If $S(v)=S$, the only nonmaximal smooth possibility in
	Theorem~\ref{thm_RS_leaf} is $v=s_1s_2s_3$, of length $3$.
	If $S(v)$ is proper, it is contained in $\{s_2,s_3\}$, and
	the longest representative of this $\dyn B_2/\dyn A_1$
	quotient also has length $3$.
	Hence $\ell(w)\leq3+3=6$ in either case.
	Both cases contradict $\ell(w)\in\{7,8\}$.
	
	\medskip
	(2) Type $\dyn C_3$.
	These two ideals also appear in \cite[Example~5.6]{BHL25}.
	We give a direct proof using the BP decomposition.
	Again, the possible leaves are $s_1$ and $s_3$.
	
	First suppose that $s=s_1$, so $K=\{s_2,s_3\}$.
	Then we have
	\[
	\Phi(u)= \Phi_H^+ \cap\Phi_K^+
	=\{e_2-e_3,e_2+e_3,2e_3\}.
	\]
	Since $X(u)$ is smooth, $\ell(u)=3$.
	The only elements of length $3$ in $W_K$ are
	$s_2s_3s_2$ and $s_3s_2s_3$.
	Table~\ref{table_C2_example} shows that only $s_3s_2s_3$ is smooth. Thus $D_{\sfL}(u)=\{s_3\}$.
	
	Minimal representatives  in $W^K$   have one element in each length
	$0,\ldots,5$. In lengths $2$ and~$3$, they are
	$s_2s_1$ and $s_3s_2s_1$, respectively.
	Thus $v=s_2s_1$ for $\Phi_{\dyn C, 5}^+$ and $v=s_3s_2s_1$ for $\Phi_{\dyn C, 6}^+$.
	In both cases $s_2\in S(v)\cap K$, contradicting the BP condition
	$S(v)\cap K\subseteq D_{\sfL}(u)=\{s_3\}$.
	
	Now suppose that $s=s_3$, so $K=\{s_1,s_2\}$.
	The smooth quotient representatives that are not of the form $w_0w_{0,K}$ are $e$, $s_3$, and  $s_3s_2s_3$.
	Since $e_2+e_3\in \Phi_H^+\setminus\Phi_K^+$ and $2e_2 \not \in \Phi^+_H$,  Proposition~\ref{prop:BP_restriction} implies
	$e_2+e_3\in\Phi^K(v)$ and $2e_2 \not \in \Phi^K(v)$.
	However, $\Phi^K(e)=\varnothing$, $\Phi^K(s_3)=\{2e_3\}$,
	and $\Phi^K(s_3s_2s_3)=\{2e_2,e_2+e_3,2e_3\}$.
	This is again a contradiction.
	
	\medskip
	(3) Type $\dyn D_4$.
	By Theorem~\ref{thm_RS_leaf} and the preceding observation,
	$S(v)$ is connected and  proper.
	Every connected proper subdiagram containing the chosen leaf $s$ is a path of type $\dyn A_m$ with $m\leq 3$ and $s$ at one end.
 	Its quotient by the remaining
	nodes has longest representative of length $m\leq3$.
	It follows that
	\[
	\ell(w)=\ell(v)+\ell(u)\leq3+6=9,
	\]
	contrary to $\ell(w)=|\Phi_H^+|\in\{10,11\}$.
\end{proof}

Now we prove the necessity of Theorem~\ref{thm_main}.
\begin{proposition}\label{prop:necessity}
	If $H$ is realizable in type~$\dyn B_n,\dyn C_n$, or $\dyn D_n$, then its Hessenberg
	function satisfies condition~\eqref{eq:realizability-condition}.
\end{proposition}
\begin{proof}
	Suppose that condition~\eqref{eq:realizability-condition}
	fails. We exhibit a restriction to a coordinate root subsystem
	that is not realizable, contradicting
	Corollary~\ref{cor:coordinate_restriction}.	
	We denote by $h = h_H$ the Hessenberg function of $H$, and let $j = \ind(H)$ be its index.
	
	\smallskip\noindent\emph{Type $\dyn B$.}
	Failure means $h(j)>n$ and $j \neq n-1$.
	The condition holds automatically when $j=0$ or $j=n$.
	Thus $1\leq j\leq n-2$.
	Consider the coordinates $j, j+1,n$.
	All three roots $e_j - e_{j+1}, e_j - e_n, e_{j+1} - e_n$ and all three short roots occur, as does
	$e_{j+1}+e_n$. The root $e_j+e_{j+1}$ is absent,
	and $e_j+e_n$ is the only undecided root. See Figure~\ref{fig_necessity_B}.
	The restricted type $\dyn B_3$ ideal has cardinality $7$ or $8$.
	Lemma~\ref{lem:small-rank-obstructions}(1) and
	Corollary~\ref{cor:coordinate_restriction} show that this restriction is not realizable.
	
	\smallskip\noindent\emph{Type $\dyn C$.}
	The cases $j=0,1$ cannot fail; for $j=1$, we have $h(0)+h(1)=h(1)\leq 2n-1$. If $j\geq2$ and $h(j)\leq n$, then Remark~\ref{rmk_increasing} gives
	$h(j-1)+h(j)\leq 2h(j)\leq 2n$. Hence failure implies $j\geq2$ and $h(j)>n$.
	Since $2e_j\notin \Phi_H^+$, the last root in column $j$ is $e_j+e_k$
	for a unique $k>j$, and $h(j)=2n+1-k$.
	Failure implies $h(j-1)\geq k$, so $e_{j-1}-e_k\in \Phi_H^+$.
	Consider the coordinates $j-1,j,k$.
	The restricted ideal contains
	\[
	e_{j-1}-e_j,\quad e_{j-1}-e_k,\quad e_j-e_k,\quad
	e_j+e_k,\quad 2e_k.
	\]
	Here $2e_k\in \Phi_H^+$ because $k>j$.
	The roots $2e_{j-1}$ and $2e_j$ are absent by the definition
	of $j$, the index of $H$. Since $2e_j\preceq e_{j-1}+e_j$, the lower ideal
	property also excludes $e_{j-1}+e_j$. The only undecided root is $e_{j-1}+e_k$. See Figure~\ref{fig_necessity_C}.
	After relabeling, this is $\Phi^+_{\dyn C, 5}$ or $\Phi^+_{\dyn C, 6}$ from
	Lemma~\ref{lem:small-rank-obstructions}(2).
	Thus the restriction is not realizable.
	
	\smallskip\noindent\emph{Type $\dyn D$.}
	The cases $j=0,n-2$ cannot fail.
	If $j=n-1$, the last column is not full, so $h(j)\leq n^\varepsilon$ for some $\varepsilon\in\{+,-\}$.
	Hence failure forces $1\leq j\leq n-3$.
	Consider the coordinates
	$j,j+1,n-1,n$. The resulting ideal contains all six roots on
	$j+1,n-1,n$, together with
	\[
	e_j-e_{j+1},\quad e_j-e_{n-1},\quad e_j-e_n,\quad e_j+e_n.
	\]
	The root $e_j+e_{j+1}$ is absent and $e_j+e_{n-1}$
	is the only undecided root. See Figure~\ref{fig_necessity_D}.
	This gives a type $\dyn D_4$ ideal of
	cardinality $10$ or $11$, forbidden by
	Lemma~\ref{lem:small-rank-obstructions}(3).
	Thus the restriction is not realizable.
	
	In every case, this contradicts
	Corollary~\ref{cor:coordinate_restriction}.
\end{proof}

\begin{figure}[htb!]
	\centering
	\begin{subfigure}[b]{0.3\textwidth}
		\begin{tikzpicture}
			\matrix (m) [matrix of math nodes, left delimiter=., right delimiter=., nodes={anchor=west},] {
				e_j-e_{j+1} && \\
				e_j-e_n & e_{j+1}-e_n &\\
				e_j & e_{j+1} & e_n \\
				e_j+e_n & e_{j+1}+e_n &\\
				e_{j}+e_{j+1} && \\
			};
			
			\node [
			draw, thick, red, rounded corners,
			inner xsep=0pt,
			inner ysep=0pt,
			fit = (m-5-1) (m-5-1)
			] {};

			\node [
			draw, dashed, very thick, blue, rounded corners,
			inner xsep=0pt,
			inner ysep=0pt,
			fit = (m-4-1) (m-4-1)
			] {};
		\end{tikzpicture}
		\caption{$\dyn B_3$}\label{fig_necessity_B}
	\end{subfigure}~
	\begin{subfigure}[b]{0.3\textwidth}
		\begin{tikzpicture}
			\matrix (m) [matrix of math nodes, left delimiter=., right delimiter=., nodes={anchor=west}] {
				e_{j-1}-e_j && \\
				e_{j-1}-e_k & e_j - e_k & \\
				e_{j-1}+e_k & e_j + e_k & 2 e_k \\
				e_{j-1}+e_j & 2e_j & \\
				2e_{j-1} && \\
			};
			
			\node [
			draw, thick, red, rounded corners,
			inner xsep=0pt,
			inner ysep=0pt,
			fit = (m-5-1) (m-5-1)
			] {};
			
			\node [
			draw, thick, red, rounded corners,
			inner xsep=0pt,
			inner ysep=0pt,
			fit = (m-4-2) (m-4-2)
			] {};		
			\node [
			draw, thick, red, rounded corners,
			inner xsep=0pt,
			inner ysep=0pt,
			fit = (m-4-1) (m-4-1)
			] {};
			
			\node [
			draw, dashed, very thick, blue, rounded corners,
			inner xsep=0pt,
			inner ysep=0pt,
			fit = (m-3-1) (m-3-1)
			] {};
		\end{tikzpicture}
		\caption{$\dyn C_3$}\label{fig_necessity_C}
	\end{subfigure}~
	\begin{subfigure}[b]{0.3\textwidth}
		\begin{tikzpicture}
			\matrix (m) [matrix of math nodes, left delimiter=., right delimiter=., nodes={anchor=west},] {
				e_j-e_{j+1} && \\
				e_j - e_{n-1} & e_{j+1} - e_{n-1} & \\
				e_j-e_n & e_{j+1}-e_n & e_{n-1}-e_n\\
				e_j + e_n & e_{j+1} + e_n & e_{n-1}+e_n \\
				e_j + e_{n-1} & e_{j+1}+e_{n-1} & \\
				e_{j}+e_{j+1} && \\
			};
			
			\node [
			draw, thick, red, rounded corners,
			inner xsep=0pt,
			inner ysep=0pt,
			fit = (m-6-1) (m-6-1)
			] {};

			\node [
			draw, dashed, very thick, blue, rounded corners,
			inner xsep=0pt,
			inner ysep=0pt,
			fit = (m-5-1) (m-5-1)
			] {};
		\end{tikzpicture}
		\caption{$\dyn D_4$}\label{fig_necessity_D}
	\end{subfigure}~
	\caption{Hessenberg spaces considered in Proposition~\ref{prop:necessity}. Red boxed roots are omitted and blue dashed boxed roots are undecided.}
\end{figure}

\section{\texorpdfstring{Type $\dyn A$ smooth representatives}{Type A smooth representatives}}
\label{sec_type_A}\label{subsec:chain-construction}
In this section, we recall Haiman’s correspondence between Hessenberg functions and codominant permutations in type \(\dyn A\)~\cite[Proposition~3.1]{Haiman} (see also~\cite[Section~1]{AN24_Haiman}). We give a reduced expression for the corresponding permutation and derive a descent property used in types \(\dyn B\) and \(\dyn D\).

Let $D\subseteq\Phi^+(\dyn A_{n-1})$ be a lower root ideal,
and let $h=h_D\colon[n]\to[n]$ be its Hessenberg function:
\[
h(i)=\max\bigl(\{k\mid e_i-e_k\in D\}\cup\{i\}\bigr).
\]
Thus $i\leq h(i)\leq n$ and $h(1)\leq\cdots\leq h(n)$.
The corresponding codominant permutation is the
lexicographically greatest $x\in\mathfrak S_n$ satisfying
$x(i)\leq h(i)$ for all $i$.
It is $312$-avoiding and smooth (see
\cite[Section~1]{AN24_Haiman}).

\begin{lemma}\label{lem:type-A} Let $D\subseteq\Phi^+(\dyn A_{n-1})$ be a lower root ideal,
	and let $h = h_D\colon[n]\to[n]$ be its Hessenberg function.
	Define
	\begin{equation}\label{eq:wA}
		c_i=s_{h(i)-1}s_{h(i)-2}\cdots s_i,
		\qquad
		w_D=c_1c_2\cdots c_{n-1},
	\end{equation}
	where $c_i=e$ if $h(i)=i$.
	Then $w_D$ is a reduced expression for the codominant permutation
	associated to $h$. In particular, $X(w_{D})$ is smooth and
	\[
	\Phi(w_{D})=\Phi(w_{D}^{-1})=D.
	\]
	Furthermore, if $e_i-e_j\in D$ for all $r\leq i<j\leq n$
	for some $r$, then
	\begin{equation}\label{eq:wA-descents}
		\{s_r,\ldots,s_{n-1}\}\subseteq D_{\sfR}(w_{D})
		=D_{\sfL}(w_{D}^{-1}).
	\end{equation}
\end{lemma}

\begin{proof}
	We first identify the permutation defined by the product.
	Before applying $c_i$ on the right, the entries in positions
	$i,\ldots,n$ are the unused integers in increasing order.
	The previous $i-1$ entries are all at most $h(i)$, since
	$h(1)\leq\cdots\leq h(n)$.
	There are therefore exactly $h(i)-i+1$ unused integers at most
	$h(i)$, and the largest of them occupies position $h(i)$.
	Right multiplication by
	$c_i=s_{h(i)-1}\cdots s_i$ moves this entry into position $i$
	and leaves the remaining unused entries in increasing order.
	Induction shows that $w_{D}(i)$ is the largest unused
	integer at most $h(i)$.
	At this step it creates exactly $h(i)-i$ inversions.
	Consequently, $\ell(w_{D})=\sum_{i=1}^{n-1}(h(i)-i)$,
	which equals the number of simple reflections in the product.
	Thus the expression is reduced.
	
	By \cite[Lemma~2.2]{AN24_Haiman},
	\[
	s_{e_a-e_b}\leq w_{D}
	\quad\Longleftrightarrow\quad b\leq h(a)
	\qquad(1\leq a<b\leq n).
	\]
	Thus $\Phi(w_{D})=D$, and
	Corollary~\ref{cor_inverse} gives $\Phi(w_D^{-1})=D$.
	
	Finally, the hypothesis on $D$ implies $h(i)=n$ for $i\geq r$.
	Consequently, $c_r\cdots c_{n-1}$ is the usual reduced
	expression for $w_{0,J_r}$, where $J_r =\{s_r,\ldots,s_{n-1}\}$.
	Thus $w_{D}=y w_{0,J_r}$ length additively, which gives
	\eqref{eq:wA-descents}.
\end{proof}

\begin{remark}
	Let $D \subseteq \Phi^+(\dyn{A}_{n-1})$ be a lower root ideal and let $H$ be the Hessenberg space with $\Phi_H^+ = D$. We denote by $h \colon [n] \to [n]$ the corresponding Hessenberg function.
	Fixing the second flag in the relative Schubert variety
	description in \cite[Proposition~3.1]{Haiman} and \cite[Section~1]{AN24_Haiman} gives that the Schubert variety $X(w_{D})$ is equal to
	\begin{equation}\label{eq:type-A-flags}
		X_H
		\colonequals \{F_\bullet\in\operatorname{Fl}(n)\mid
		F_i\subseteq E_{h(i)}\text{ for }1\leq i\leq n\},
	\end{equation}
	where $E_\bullet$ is the standard flag.
	This description exhibits $X(w_D)$ as an iterated projective
	bundle with successive fibers $\mathbb P^{h(i)-i}$.
\end{remark}

For the classical types, we write signed permutations as
$w=[w(1),\ldots,w(n)]$, acting by
$w(e_i)=\operatorname{sgn}(w(i))e_{|w(i)|}$.
The simple reflection $s_i$ for $i<n$ exchanges $e_i,e_{i+1}$.
The last simple reflection changes the sign of $e_n$ in types $\dyn B, \dyn C$, and
sends $(e_{n-1},e_n)$ to $(-e_n,-e_{n-1})$ in type~$\dyn D$.

For a Hessenberg space $H$ of type $\dyn B_n$ or $\dyn D_n$,
let $K_{\dyn A}=\{s_1,\ldots,s_{n-1}\}$ and put
\[
H_{\dyn A}=H\cap\mathfrak l_{K_{\dyn A}},
\qquad
\Phi_{H_{\dyn A}}^+=\Phi_H^+\cap\Phi_{K_{\dyn A}}^+,
\qquad
\Phi^{K_{\dyn A}}(H) = \Phi_H^+\setminus\Phi_{H_{\dyn A}}^+.
\]
We write $h=h_H$ for the Hessenberg function of $H$, and
$h_{\dyn A}=h_{H_{\dyn A}}\colon[n]\to[n]$ for that of its
type $\dyn A$ part. Explicitly,
\[
h_{\dyn A}(i)
=\max\bigl(\{k\mid e_i-e_k\in\Phi_{H_{\dyn A}}^+\}
\cup\{i\}\bigr)
\qquad(1\leq i\leq n).
\]
Thus $i\leq h_{\dyn A}(i)\leq n$ and
$h_{\dyn A}(1)\leq\cdots\leq h_{\dyn A}(n)$.
Applying Lemma~\ref{lem:type-A} with
$D=\Phi_{H_{\dyn A}}^+$ and $h=h_{\dyn A}$, define
\[
w_{\dyn A}=w_{\dyn A, H}  \colonequals w_{ \Phi_{H_{\dyn A}}^+}.
\]
See Lemma \ref{lem:type-A} for the notation $w_{ \Phi_{H_{\dyn A}}^+}$.  Then $X(w_{\dyn A})$ is smooth and
$\Phi(w_{\dyn A})=\Phi_{H_{\dyn A}}^+$.

\begin{proposition}\label{prop:type-A-gluing}
	Let $H$ be a Hessenberg space of type $\dyn B_n$ or $\dyn D_n$ and $v\in W^{K_{\dyn A}}$.
	Suppose that $X^{K_{\dyn A}}(v)$ is smooth, $\Phi^{K_{\dyn A}}(v) = \Phi^{K_{\dyn A}}(H)$, and $S(v)\cap K_{\dyn A}\subseteq D_{\sfR}(w_{\dyn A})$.
	Then $w=v\,w_{\dyn A}^{-1}$
	is a smooth BP decomposition with respect to $K_{\dyn A}$, and $H_w=H$.
	The projection is a Zariski-locally trivial bundle
	$X(w) \to X^{K_{\dyn A}}(v)$ with fiber $X_{\dyn A_{n-1}}(w_{\dyn A}^{-1})$.
\end{proposition}
\begin{proof}
	Since $w_{\dyn A}^{-1}\in W_{K_{\dyn A}}$, the product  $w = v w_{\dyn A}^{-1}$ is a parabolic decomposition.
	The descent hypothesis becomes
	$S(v)\cap K_{\dyn A}\subseteq D_{\sfL}(w_{\dyn A}^{-1})$, which is exactly the
	BP criterion in~\eqref{eq_def_of_BP}.
	Theorem~\ref{thm:BP-criterion} shows that $X(w)$ is smooth and that the projection $X(w)\to X^{K_A}(v)$ is a Zariski-locally trivial bundle with fiber $X_{A_{n-1}}(w_A^{-1})$.
	Furthermore, Proposition~\ref{prop:BP_restriction} gives
	\[
	\Phi(w)=\Phi(w_{\dyn A}^{-1})\sqcup\Phi^{K_{\dyn A}}(v)= \Phi_{H_{\dyn A}}^+ \sqcup \Phi^{K_{\dyn A}}(H) = \Phi_H^+.
	\]
	Hence the result follows.
\end{proof}

\section{Type $\dyn C$}\label{sec_type_C}
We prove sufficiency in type $\dyn C$ by constructing a smooth Schubert variety through
containment conditions on isotropic flags. The corresponding Weyl group
representative is recorded separately in Remark~\ref{rmk:C-representative}.

\begin{proposition}\label{prop_type_C}
	Let $H$ be a Hessenberg space of type $\dyn C_n$, and write
	$h=h_H$ and $j=\ind(H)$.
	Set $h(-1)=h(0)=0$. If $h(j-1)+h(j)\leq 2n$, then $H$ is realizable.
\end{proposition}
\begin{proof}
	Let $(V, \omega)$ be a symplectic vector space of dimension $2n$.
	Choose a symplectic basis $f_1,\ldots,f_{2n}$, and write
	$\bar a=2n+1-a$.
	We use the convention
	\[
	\omega(f_a,f_{\bar b})=\delta_{ab}
	\qquad(1\leq a,b\leq n).
	\]
	Let $E_k=\langle f_1,\ldots,f_k\rangle$ and $E_0=0$
	so that $E_k^\perp=E_{2n-k}$.
	Identify $G/B$ with the variety of complete isotropic flags
	$F_1\subset\cdots\subset F_n$ in $V$, and define
	\begin{equation}\label{eq:C-incidence-variety}
		X_H \colonequals \left\{ F_\bullet\in G/B \mid
		F_i\subseteq E_{h(i)} \text{ for }1\leq i\leq j \right\}.
	\end{equation}
	When $j=0$, these conditions are empty.
	In this case $\Phi_H^+=\Phi^+$, so
	$X_H=G/B=X(w_0)$ realizes $H$.
	We therefore assume that $j\geq1$.
	
	\smallskip\noindent
	\textsf{Step 1. Smoothness and dimension.}
	By Remark~\ref{rmk_increasing}, $h(1)\leq\cdots\leq h(j)$.
	If $j\geq2$, the assumed inequality implies
	$h(j-1)\leq n$.
	Thus $E_{h(i)}$ is isotropic for every $i<j$.
	
	Starting with $F_0=0$, choose $F_i$ successively for
	$1\leq i<j$.
	Once $F_{i-1}$ has been chosen, the possible extensions
	$F_i$ are parametrized by $\mathbb P(E_{h(i)}/F_{i-1})
	\cong\mathbb P^{h(i)-i}$.
	Every such extension is isotropic because
	$F_i\subseteq E_{h(i)}$ and $E_{h(i)}$ is isotropic.
	
	At the last constrained step, we have
	\[
	F_{j-1}
	\subseteq E_{h(j-1)}
	\subseteq E_{2n-h(j)}
	=E_{h(j)}^\perp
	\]
	by the assumption $h(j-1) + h(j) \leq 2n$.
	Here $F_{j-1}=E_{h(j-1)}=0$ when $j=1$.
	Consequently,
	\[
	E_{h(j)}\subseteq F_{j-1}^\perp.
	\]
	Every extension
	$F_j=F_{j-1}\oplus\mathbb C v$ with
	$v\in E_{h(j)}\setminus F_{j-1}$ is isotropic. Indeed,
	the cross terms vanish because $v\in F_{j-1}^\perp$,
	and $\omega(v,v)=0$.
	Hence the choices of $F_j$ form $\mathbb P(E_{h(j)}/F_{j-1})
	\cong\mathbb P^{h(j)-j}$.
	
	These successive choices define a tower of projective bundles.
	After $F_j$ has been chosen, completing the flag is equivalent
	to choosing a complete isotropic flag in the symplectic
	quotient $F_j^\perp/F_j$.
	This gives a relative symplectic flag bundle with fiber
	the complete flag variety of type $\dyn C_{n-j}$.
	When $j=n$, the fiber is a point.
	It follows that $X_H$ is smooth and irreducible, with
	\[
	\dim X_H
	=\sum_{i=1}^{j}(h(i)-i)+(n-j)^2.
	\]
	The first $j$ columns of $\Phi_H^+$ contain $h(i)-i$ roots
	each, and all positive roots on the coordinates
	$j+1,\ldots,n$ belong to $\Phi_H^+$.
	Thus
	\[
	\dim X_H=|\Phi_H^+|.
	\]
	
	The conditions defining $X_H$ are closed and $B$-stable.
	Since $G/B$ has finitely many $B$-orbits and $X_H$ is
	irreducible, one of these orbits is dense in $X_H$.
	Therefore $X_H=X(w)$ for some $w\in W$.
	
	\smallskip\noindent
	\textsf{Step 2. The reflection set.}
	For every positive root $\alpha$, the Bruhat decomposition
	and the definition of $X_H$ give
	\[
	\begin{aligned}
		\alpha\in\Phi(w)
		&\iff s_\alpha\leq w \quad \text{($\because$ definition of $\Phi(w)$)}\\
		&\iff s_\alpha B/B\in X_H \quad \text{($\because X_H = X(w)$)}\\
		&\iff s_\alpha E_i\subseteq E_{h(i)}
		\quad\text{for all }1\leq i\leq j.
	\end{aligned}
	\]
	We check these containment conditions for the three kinds
	of positive roots.
	
	For $\alpha=e_a-e_b$ with $a<b$, the reflection exchanges
	$\mathbb C f_a$ and $\mathbb C f_b$, together with $\mathbb C f_{\bar{a}}$ and $\mathbb C f_{\bar{b}}$.
	Among the subspaces $E_i$ with $i\leq j$, only those with
	$a\leq i<b$ can change.
	For such~$i$, the containment condition is $b\leq h(i)$.
	By the monotonicity of $h$ on $[j]$, all the required
	conditions hold if and only if
	\[
	a>j
	\quad\text{or}\quad
	a\leq j\text{ and }b\leq h(a).
	\]
	
	For $\alpha=e_a+e_b$ with $a<b$, the reflection exchanges
	$\mathbb C f_a$ with $\mathbb C f_{\bar b}$ and
	$\mathbb C f_b$ with $\mathbb C f_{\bar a}$.
	If $a>j$, it fixes every $E_i$ with $i\leq j$.
	If $a<j$, then $h(a)\leq n<\bar b$,
	whereas $f_{\bar b}\in s_\alpha E_a$.
	Thus the containment condition fails.
	If $a=j$, then $b>j$, and the only condition is
	$\bar b\leq h(j)$.
	Consequently, this root belongs to $\Phi(w)$ if and only if
	\[
	a>j
	\quad\text{or}\quad
	a=j\text{ and }2n+1-b\leq h(j).
	\]
	
	Finally, for $\alpha=2e_a$, the reflection exchanges
	$\mathbb C f_a$ and $\mathbb C f_{\bar a}$.
	If $a>j$, all the required subspaces are fixed.
	If $a\leq j$, the root $2e_a$ is absent
	from $\Phi_H^+$, so the column bound gives
	\[
	h(a)\leq 2n-a<\bar a.
	\]
	Since $f_{\bar a}\in s_\alpha E_a$, the containment
	condition fails.
	Hence $2e_a\in\Phi(w)$ if and only if $a>j$.
	
	By the column description in
	Section~\ref{sec:hessenberg-functions}, these conditions
	describe exactly the roots in~$\Phi_H^+$.
	Therefore, we obtain $\Phi(w)=\Phi_H^+$.
	Since $X(w)=X_H$ is smooth, its tangent space at the
	identity is
	\[
	T_eX(w)
	=\bigoplus_{\alpha\in\Phi(w)}\mathfrak g_{-\alpha}
	=\bigoplus_{\alpha\in\Phi_H^+}\mathfrak g_{-\alpha}.
	\]
	Thus $H_w=H$, proving realizability.
\end{proof}

\begin{remark}\label{rmk:C-representative}
	Keep the notation $h=h_H$ and $j=\ind(H)$ from
	Proposition~\ref{prop_type_C}, and assume its realizability
	condition.
	The geometric construction also determines a smooth representative.
	Put $R_r=\{s_r,\ldots,s_n\}$ and $R_{n+1}=\varnothing$.
	For $1\leq r\leq j$, let
	\[
	v_r=\begin{cases}
		e,&h(r)=r,\\
		s_{h(r)-1}s_{h(r)-2}\cdots s_r,&r<h(r)\leq n,\\
		s_{2n-h(r)+1}s_{2n-h(r)+2}\cdots s_n
		s_{n-1}\cdots s_r,&n<h(r)\leq2n-r.
	\end{cases}
	\]
	Define
	\begin{equation}\label{eq_wh_type_C}
		w_h=v_1v_2\cdots v_jw_{0,R_{j+1}}.
	\end{equation}
	Then the product in~\eqref{eq_wh_type_C} is reduced, and $X_H = X(w_h)$.

More precisely, the displayed word for $v_r$ contains exactly $h(r)-r$ simple reflections and sends $\langle f_r\rangle$ to $\langle f_{h(r)}\rangle$.
Since each simple reflection changes the index of a coordinate line by at most one, any element sending $\langle f_r\rangle$ to
$\langle f_{h(r)}\rangle$ has length at least $h(r)-r$.
As $W_{R_{r+1}}$ fixes $\langle f_r\rangle$, it follows that the displayed word is reduced and that $v_r$ is the minimal representative of its coset in $W_{R_r}/W_{R_{r+1}}$.
Since $v_{r+1}\cdots v_j w_{0,R_{j+1}}\in W_{R_{r+1}}$ for each
$1\le r\le j$, the length formula for parabolic decompositions gives
\[
\ell(w_h)
=\sum_{r=1}^j \ell(v_r)+\ell(w_{0,R_{j+1}})
=\sum_{r=1}^j (h(r)-r)+(n-j)^2
=\dim X_H.
\]
For $t<r\le j$, monotonicity of the Hessenberg function $h$ and~\eqref{eq:realizability-condition} give $h(t)\le h(r)$ and $h(t)+h(r)\le h(j-1)+h(j)\le 2n$.
Each simple reflection $s_k$ occurring in $v_t$ has $k<h(t)$,
so $k<h(r)<2n-k$. Thus $s_k$ preserves $E_{h(r)}$, and hence
so does $v_1\cdots v_{r-1}$.
The product \(v_{r+1}\cdots v_jw_{0,R_{j+1}}\) fixes \(E_r\), and $v_rE_r=E_{r-1}+\langle f_{h(r)}\rangle\subseteq E_{h(r)}$.
Hence $w_hE_\bullet\in X_H$. Since $X_H$ is closed, $B$-stable,
and irreducible, the dimension equality gives $X(w_h)=X_H$.	
	
The reduced expression for $w_h$ in~\eqref{eq_wh_type_C} can be read directly from the diagram. Label the boxes in column $i$, from top to bottom, by
	\[
	i,i+1,\ldots,n-1,n,n-1,\ldots,i+1,i.
	\]
	Read the shaded labeled boxes in the first $n$ columns,
	taking columns from left to right and reading each column
	from bottom to top. This gives~\eqref{eq_wh_type_C}.
	For the Hessenberg space in Figure~\ref{fig_C5_example},
	the resulting word is $s_1s_3s_2s_3s_4s_5s_4s_5$.
	
	\begin{center}
		{
			\pgfmathtruncatemacro{\n}{5}%
			\pgfmathtruncatemacro{\twoN}{10}%
			\begin{tikzpicture}[x=5mm,y=5mm]
				\foreach[count=\i from 1] \ai in {1,2,1,3,1}{%
					\ifnum\ai>0
					\foreach \y in {1, ..., \ai}{%
						\filldraw[gray!40]  (\i-1, \twoN - \y -\i + 1) rectangle  (\i, \twoN - \y -\i) ;
					}%
					\fi
					\draw[thick] (\i-1, \i-1)--(\i,\i-1)--(\i,\i);
				}%
				
				\draw[step=1,black!40] (0,0) grid (\n,\twoN);
				\draw[thick] (0,0) rectangle (\n,\twoN);		
				
				\foreach[count=\i from 1] \ai in {1,2,1,3,1}{%
					\draw[thick] (\i-1, \i-1)--(\i,\i-1)--(\i,\i);
					\draw[thick] (\i-1, \twoN-\i+1)--(\i-1,\twoN-\i)--(\i, \twoN-\i);
				}
				
				\foreach \x in {1,...,5}{
					\pgfmathsetmacro{\yvalue}{\n - \x+1}
					\foreach[count = \i from \x] \y in {1,...,\yvalue}{
						\node at (\x-0.5, \twoN - \i-0.5) {\i};
						\node at (\x-0.5, \i-0.5){\i};
					}
				}
				
				\draw[dashed] (0,0)--(\n,\n);
				\draw (0,\twoN)--(\n,\twoN-\n);
				
			\end{tikzpicture}%
		}
	\end{center}
\end{remark}

\section{Type $\dyn B$}
\label{sec_type_B}
Keep $K_{\dyn A}=\{s_1,\ldots,s_{n-1}\}$ and the notation
$H_{\dyn A}$, $h_{\dyn A}$, $\Phi_{H_{\dyn A}}^+$,
$\Phi^{K_{\dyn A}}(H)$, and $w_{\dyn A}$ from
Section~\ref{sec_type_A}.
Throughout this section, write $h=h_H$ and $j=\ind(H)$.
For $1\leq r\leq n$, put
\begin{align*}
	A_r^{\dyn B} &=\{e_i\mid r\leq i\leq n\},
	& B_r^{\dyn B} &=A_r^{\dyn B}\sqcup\{e_i+e_k\mid r\leq i<k\leq n\}, \\
	R_r&=\{s_r,\ldots,s_n\},
	& J_r &= \{s_r,\ldots,s_{n-1}\}, \\
	a_r^{\dyn B}&=s_rs_{r+1}\cdots s_n
	& b_r^{\dyn B}&=(s_n)(s_{n-1}s_n)\cdots(s_rs_{r+1}\cdots s_n).
\end{align*}
In particular $a_n^{\dyn B}=b_n^{\dyn B}=s_n$, and $J_{n} = \varnothing$.

\begin{lemma}\label{lem_B_short_leaf}
	The elements $a_r^{\dyn B}, b_r^{\dyn B}$ belong to $W^{K_{\dyn A}}$ and give smooth partial Schubert varieties with $\Phi^{K_{\dyn A}}(a_r^{\dyn B})=A_r^{\dyn B}$ and $\Phi^{K_{\dyn A}}(b_r^{\dyn B})=B_r^{\dyn B}$.
	Moreover, both supports meet $K_{\dyn A}$ in $\{s_r,\ldots,s_{n-1}\}$.
\end{lemma}
\begin{proof}
	The only right descent of $a_r^{\dyn B}$ is $s_n$, so
	$a_r^{\dyn B} \in W^{K_{\dyn A}}$. For $r<n$, the smoothness of
	$X^{K_{\dyn A}}(a_r^{\dyn B})$ follows from the short-node case of
	Theorem~\ref{thm_RS_leaf}, applied to its support.
	For $r=n$, the variety is $\mathbb P^1$.
	
	The subword criterion gives
	\[
	[e,a_r^{\dyn B}]\cap W^{K_{\dyn A}}=\{e,a_n^{\dyn B},a_{n-1}^{\dyn B},\ldots,a_r^{\dyn B}\}.
	\]
	For the short root $e_i$, the minimal representative of
	$s_{e_i}W_{K_{\dyn A}}$ is $a_i^{\dyn B}$.
	Therefore, $\overline{s_{e_i}}^{K_{\dyn A}} \leq a_r^{\dyn B}$ if and only if  $i \geq r$.
	
	On the other hand, for $i < k$, the reflection $s_{e_i+e_k}$ has two negative entries in signed
	one-line notation. Since right multiplication by $W_{K_{\dyn A}}$ only permutes entries, every element of $s_{e_i+e_k} W_{K_{\dyn A}}$ has exactly two negative entries. However, every element of $[e, a_r^{\dyn B}] \cap W^{K_{\dyn A}}$ has at most one negative entry.
	Thus, $\overline{s_{e_i+e_k}}^{K_{\dyn A}} \not\leq a_r^{\dyn B}$. Consequently, we get $\Phi^{K_{\dyn A}}(a_r^{\dyn B})=A_r^{\dyn B}$.

	The element $b_r^{\dyn B} =w_{0,R_r}w_{0,J_r}$ is the longest representative of
	$W_{R_r}/W_{J_r}$, and belongs to $W^{K_{\dyn A}}$.
	The corresponding Schubert variety $X^{K_{\dyn A}}(b_r^{\dyn B})$ is
	isomorphic to the orthogonal Grassmannian $\OG(n-r+1,2(n-r+1)+1)$.
	It is smooth, and its tangent roots are
	$\Phi_{R_r}^+\setminus\Phi_{J_r}^+=B_r^{\dyn B}$.
	Hence the result follows.
\end{proof}

\begin{proposition}\label{prop_type_B}
	Let $H$ be of type~$\dyn B_n$, and suppose that its Hessenberg function
	satisfies the condition~\eqref{eq:realizability-condition}. Then $H$ is realizable, and $\Phi^{K_{\dyn A}}(H)$ is empty, $A_r^{\dyn B}$, or $B_r^{\dyn B}$
	for some $r$. A smooth representative $w$ of $H$ is
	\begin{equation}\label{eq:B-realizer}
		w=v\,w_{\dyn A}^{-1},\qquad
		v=\begin{cases}
			e,&\Phi^{K_{\dyn A}}(H)=\varnothing,\\
			a_r^{\dyn B},&\Phi^{K_{\dyn A}}(H)=A_r^{\dyn B},\\
			b_r^{\dyn B},&\Phi^{K_{\dyn A}}(H)=B_r^{\dyn B}.
		\end{cases}
	\end{equation}
\end{proposition}
\begin{proof}
	If $j=0$, the ideal is full and $\Phi^{K_{\dyn A}}(H)=B_1^{\dyn B}$.
	Suppose $j>0$ and $h(j)\leq n$.
	Then $e_j\notin \Phi_H^+$, and all columns with index greater than $j$ are full. Therefore
	\[
	\Phi^{K_{\dyn A}}(H) =\begin{cases}
		\varnothing,&j=n,\\
		B_{j+1}^{\dyn B},&j<n.
	\end{cases}
	\]
	In the remaining case, $h(j)>n$ and $j=n-1$. Since column $j$ is not full, $h(j)\leq n+1$, and hence $h(n-1)=n+1$. Thus the root $e_{n-1}$ occurs but $e_{n-1}+e_n$ does not. Since $e_{n-1}+e_n\preceq e_i+e_k$ for all $i<k$, no root of the form $e_i+e_k$ belongs to $\Phi_H^+$. The short roots in $\Phi_H^+$ form $A_r^{\dyn B}$.
	This proves the asserted possibilities for $\Phi^{K_{\dyn A}}(H)$.
	
	If $\Phi^{K_{\dyn A}}(H)=\varnothing$, Lemma~\ref{lem:type-A} applies directly.
	Otherwise, $e_r\in \Phi^{K_{\dyn A}}(H)$. Since $\Phi_H^+$ is a lower root ideal,
	\[
	\{e_i-e_k\mid r\leq i<k\leq n\}\subseteq \Phi_{H_{\dyn A}}^+.
	\]
	Therefore Lemma~\ref{lem:type-A} gives
	\[
	S(v)\cap K_{\dyn A}=\{s_r,\ldots,s_{n-1}\}
	\subseteq D_{\sfR}(w_{\dyn A})=D_{\sfL}(w_{\dyn A}^{-1}).
	\]
	Lemma~\ref{lem_B_short_leaf} supplies the remaining hypotheses of
	Proposition~\ref{prop:type-A-gluing}, which proves smoothness and
	$\Phi(w)= \Phi_H^+$.
\end{proof}

Geometrically, in both cases the same projection forgets all but the
maximal isotropic subspace:
\[
X(vw_{\dyn A}^{-1})\longrightarrow X^{K_{\dyn A}}(v)
\subseteq\OG(n,2n+1).
\]
Its fiber is $X_{\dyn A_{n-1}}(w_{\dyn A}^{-1})$.
For $v=b_{j+1}^{\dyn B}$, the base consists of maximal isotropic subspaces
containing the standard $j$-plane. It is
$\OG(n-j,2(n-j)+1)$.
For $v=a_r^{\dyn B}$, the base is the smooth Schubert variety corresponding to the short simple root in Lemma~\ref{lem_B_short_leaf}.

\begin{example}
	Let $H$ be the Hessenberg space of type $\dyn B_5$ in
	Figure~\ref{fig_B5_example}, with $h_H=(2,4,6,6)$.
	Then $j=\ind(H)=4$ and $h_H(4)=6=5+1$, so $H$ satisfies the type
	$\dyn B$ realizability criterion.
	Put $K_{\dyn A}=\{s_1,s_2,s_3,s_4\}$.
	The roots in its type $\dyn A$ part and its complementary part are
	\[
	\begin{aligned}
		D\colonequals \Phi_{H_{\dyn A}}^+
		&=\{e_1-e_2,e_2-e_3,e_2-e_4,e_3-e_4,e_3-e_5,e_4-e_5\},\\
		\Phi^{K_{\dyn A}}(H)&=\{e_3,e_4,e_5\}=A_3^{\dyn B}.
	\end{aligned}
	\]
	The corresponding type $\dyn A$ Hessenberg function is
	$h_{\dyn A} = (2,4,5,5,5)$.
	Applying Lemma~\ref{lem:type-A} to $h_{\dyn A}$ gives
	\[
	w_{\dyn A}=s_1(s_3s_2)(s_4s_3)s_4,
	\qquad
	u=w_{\dyn A}^{-1}=(s_4s_3s_4)s_2s_3s_1.
	\]
	The initial factor $s_4s_3s_4$ is the longest element of
	$W_{\{s_3,s_4\}}$, and the expression for $u$ is reduced.
	Thus $\{s_3,s_4\}\subseteq D_{\sfL}(u)$.
	Take $v=a_3^{\dyn B}=s_3s_4s_5$.
	By Lemma~\ref{lem_B_short_leaf}, $v\in W^{K_{\dyn A}}$,
	$X^{K_{\dyn A}}(v)$ is smooth, and
	$\Phi^{K_{\dyn A}}(v)=A_3^{\dyn B}$.
	Moreover, $S(v)\cap K_{\dyn A}=\{s_3,s_4\}\subseteq D_{\sfL}(u)$.
	Hence $w=vu$ is a smooth BP decomposition, and
	Proposition~\ref{prop:BP_restriction} gives
	\[
	\Phi(w)=\Phi(u)\sqcup\Phi^{K_{\dyn A}}(v)
	=D\sqcup A_3^{\dyn B}=\Phi_H^+.
	\]
	Consequently, $H=H_w$ for $w=s_3s_4s_5s_4s_3s_4s_2s_3s_1$.
	
	This reduced expression can also be read directly from the
	labeled diagram below, using only the shaded boxes.
	Each label $i$ represents the simple reflection $s_i$,
	and the reflections are multiplied in the order in which
	the labels are read.
	
	First, read the shaded boxes below the blue dashed line
	from left to right. These boxes correspond to the short
	roots $e_3,e_4,e_5$ and carry the labels $3,4,5$, giving $v=s_3s_4s_5$.
	
	Next, read the shaded boxes above the dashed line,
	taking columns from right to left and reading each column
	from top to bottom. Hence
	\[
	u=s_4(s_3s_4)(s_2s_3)s_1=w_{\dyn A}^{-1}.
	\]
	Indeed, this reverses the reading order for $w_{\dyn A}$,
	which takes columns from left to right and reads each
	column from bottom to top.
	Concatenating the two readings gives
	\[
	w=
	\underbrace{s_3s_4s_5}_{v}\,
	\underbrace{s_4(s_3s_4)(s_2s_3)s_1}_{u}.
	\]
	The resulting word has one letter for each of the nine
	shaded boxes and is reduced, since the parabolic
	factorization $w=vu$ is length additive.
	\begin{center}	
		{
			\pgfmathtruncatemacro{\n}{5}%
			\pgfmathtruncatemacro{\twoN}{11}%
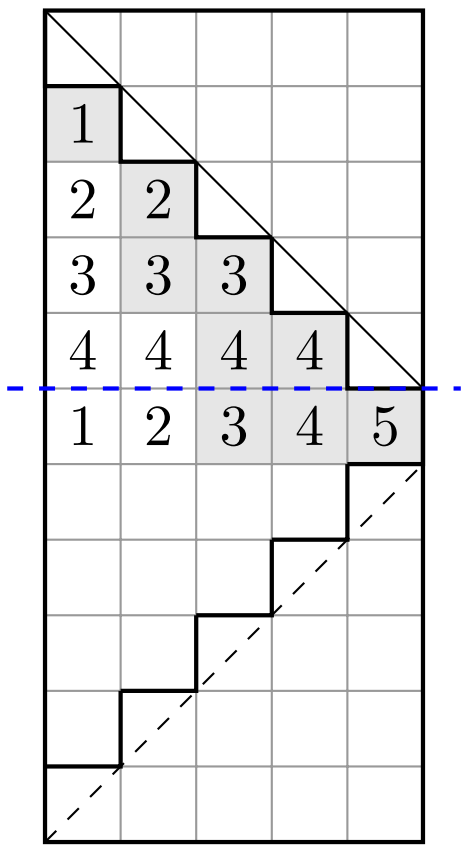
			\begin{tikzpicture}[x=5mm,y=5mm]
				\foreach[count=\i from 1] \ai in {2,4,6,6,6}{%
					\filldraw[gray!20]  (\i-1, \twoN-\i) rectangle  (\i, \twoN-\ai) ;
				}%
				\draw[step=1,black!40] (0,0) grid (\n,\twoN);
				\draw[thick] (0,0) rectangle (\n,\twoN);	
				
				\foreach[count=\i from 1] \ai in {2,4,6,6,6}{%
					\draw[thick] (\i-1, \i)--(\i,\i )--(\i,\i+1);
					\draw[thick] (\i-1, \twoN-\i+1)--(\i-1,\twoN-\i)--(\i, \twoN-\i);
				}

				\draw[dashed] (0,0) -- (\n, \n);
				\draw (0, \twoN) -- (\n, \n+1);
				
				\draw[thick, blue, dashed] (-0.5,6)--(5.5,6);
				

				\foreach \x in {1,...,4}{
					\pgfmathsetmacro{\yvalue}{\n - \x}
					\foreach[count = \i from \x] \y in {1,...,\yvalue}{
						\node at (\x-0.5, \twoN - \i-0.5) {\i};
					}
					\node at (\x-0.5, 5.5) {\x};		
				}
				\node at (4.5, 5.5) {5};
				
			\end{tikzpicture}%
		}
	\end{center}
\end{example}

\section{Type $\dyn D$}
\label{sec_type_D}
Keep $K_{\dyn A}=\{s_1,\ldots,s_{n-1}\}$ and the notation
$H_{\dyn A}$, $h_{\dyn A}$, $\Phi_{H_{\dyn A}}^+$,
$\Phi^{K_{\dyn A}}(H)$, and $w_{\dyn A}$ from
Section~\ref{sec_type_A}.
For a Hessenberg space $H$, define
\[
r_-=\min\left(\{i\mid e_i-e_n\in\Phi_H^+\}\cup\{n\}\right),
\qquad
r_+=\min\left(\{i\mid e_i+e_n\in\Phi_H^+\}\cup\{n\}\right).
\]
Let $\tau$ be the root system automorphism fixing
$e_1,\ldots,e_{n-1}$ and sending $e_n$ to $-e_n$.
It exchanges $s_{n-1}$ with $s_n$ and $n^-$ with $n^+$,
preserves Bruhat order and smoothness, and satisfies
$\Phi(\tau(w))=\tau(\Phi(w))$.
Applying $\tau$ if necessary, we assume that $r_-\leq r_+$.
All subsequent notation refers to this choice.
Moreover, we write $h=h_H$ and $j=\ind(H)$ for the
resulting Hessenberg space.

For $1\leq r\leq n-1$, put
\begin{align*}
	A_r^{\dyn D} &= \{e_i+e_n\mid r\leq i<n\},
	& B_r^{\dyn D} &= \{e_i+e_k\mid r\leq i<k\leq n\}, \\
	R_r&=\{s_r,\ldots,s_n\},
	& J_r &= \{s_r,\ldots,s_{n-1}\}, \\
	a_r^{\dyn D}&=s_rs_{r+1}\cdots s_{n-2}s_n
	& b_r^{\dyn D}&=w_{0,R_r}w_{0,J_r}.
\end{align*}
When $r=n-1$, the product $s_r\cdots s_{n-2}$ is empty,
and $a_{n-1}^{\dyn D}=b_{n-1}^{\dyn D}=s_n$.
The subgroup $W_{R_{n-1}}$ has type
$\dyn D_2=\dyn A_1\times\dyn A_1$.

\begin{lemma}\label{lem:D-quotients}
	The elements $a_r^{\dyn D},b_r^{\dyn D}$ belong to $W^{K_{\dyn A}}$ and give smooth partial Schubert varieties with $\Phi^{K_{\dyn A}}(a_r^{\dyn D})=A_r^{\dyn D}$ and $\Phi^{K_{\dyn A}}(b_r^{\dyn D})=B_r^{\dyn D}$.
	Moreover, $S(a_r^{\dyn D})\cap K_A\subseteq J_r$ and
	$S(b_r^{\dyn D})\cap K_A\subseteq J_r$.
\end{lemma}
\begin{proof}
	The support of $a_r^{\dyn D}$ is the type $\dyn A_{n-r}$ path
	$s_r,\ldots,s_{n-2},s_n$, and $a_r^{\dyn D}$ is its longest quotient
	representative after deleting $s_n$.
	It has no right descents in $K_{\dyn A}$, so the quotient is $\mathbb P^{n-r}$.
	The positive roots of this path outside its intersection with $K_{\dyn A}$
	are exactly $e_i+e_n$ for $r\leq i<n$, proving the first formula.
	
	The element $b_r^{\dyn D}$ is the longest quotient representative for
	$W_{R_r}/W_{J_r}$ and also belongs to $W^{K_{\dyn A}}$.
	Its partial Schubert variety is isomorphic to a connected
	component of \(\OG(n-r+1, 2(n-r+1))\), and is therefore smooth.
	The roots outside $\Phi_{J_r}^+$ are precisely $B_r^{\dyn D}$. Since both elements $a_r^{\dyn D}$ and $b_r^{\dyn D}$ lie in $W_{R_r}$, their supports meet $K_A$
	in subsets of $R_r\cap K_A=J_r$.
\end{proof}

\begin{proposition}\label{prop_type_D}
	Let $H$ be of type~$\dyn D_n$ and satisfy the condition~\eqref{eq:realizability-condition}.
	We may assume that $r_-\leq r_+$ holds as above.
	Then, $H$ is realizable, and $\Phi^{K_{\dyn A}}(H)$ is empty, $A_r^{\dyn D}$, or $B_r^{\dyn D}$. A smooth representative of $H$ is
	\begin{equation}\label{eq:D-realizer}
		w=v\,w_{\dyn A}^{-1},\qquad
		v=\begin{cases}
			e,&\Phi^{K_{\dyn A}}(H)=\varnothing,\\
			a_r^{\dyn D},&\Phi^{K_{\dyn A}}(H)=A_r^{\dyn D},\\
			b_r^{\dyn D},&\Phi^{K_{\dyn A}}(H)=B_r^{\dyn D}.
		\end{cases}
	\end{equation}
\end{proposition}
\begin{proof}
	First suppose that at least one of $\alpha_{n-1}$ and $\alpha_n$ is absent from $\Phi_H^+$.
	Since $r_- \leq r_+$, it follows that $e_{n-1}+e_n \notin \Phi_H^+$ and
	$\Phi^{K_{\dyn A}}(H)=\varnothing$. The type $\dyn A$ construction therefore realizes $H$.
	We may henceforth assume that both simple roots $\alpha_{n-1}$ and $\alpha_n$ occur.
	In this case, $j\leq n-2$.
	
	If $j=0$, then $\Phi_H^+=\Phi^+$ and $\Phi^{K_{\dyn A}}(H)=B_1^{\dyn D}$.
	If $j>0$ and $h(j)\leq n^\varepsilon$ for some $\varepsilon$,
	the inequality $r_-\leq r_+$ implies $e_j+e_n\notin \Phi_H^+$.
	Thus $\Phi^{K_{\dyn A}}(H) = B_{j+1}^{\dyn D}$.
	
	In the remaining case, condition~\eqref{eq:realizability-condition} gives $j=n-2$. Since column $j$ is not full, this forces $h(j)=n+1$.
	The absence of the root $e_{n-2}+e_{n-1}$ excludes every root of the form $e_i+e_k$ with $i<k<n$.
	The roots of the form $e_i+e_n$ that occur in $\Phi_H^+$
	are precisely those in $A^D_{r_+}$, with $r_+\leq n-2$.
	This proves the stated possibilities.
	
	If $\Phi^{K_{\dyn A}}(H)$ is $A_r^{\dyn D}$ or $B_r^{\dyn D}$,
	then $e_r-e_n\in\Phi_{H_{\dyn A}}^+$.
	Since $\Phi_{H_{\dyn A}}^+$ is a lower root ideal,
	\[
	\{e_i-e_k\mid r\leq i<k\leq n\}\subseteq\Phi_{H_{\dyn A}}^+.
	\]
	Lemma~\ref{lem:type-A} consequently gives
	\[
	J_r\subseteq D_{\sfR}(w_{\dyn A})
	=D_{\sfL}(w_{\dyn A}^{-1}).
	\]
	By Lemma~\ref{lem:D-quotients}, $S(v) \cap K_{\dyn A} \subseteq J_r$ so the BP descent condition holds in both cases.
	Lemma~\ref{lem:D-quotients} and
	Proposition~\ref{prop:type-A-gluing} show that the element
	defined in~\eqref{eq:D-realizer} is smooth and has reflection
	set~$\Phi_H^+$.
	If the orientation was changed by $\tau$, then $\tau(w)$
	realizes the original ideal.
\end{proof}

In all cases, the projection
\[
X(vw_{\dyn A}^{-1}) \to X^{K_{\dyn A}}(v)
\subseteq\OG^+(n,2n)
\]
has fiber $X_{\dyn A_{n-1}}(w_{\dyn A}^{-1})$.
The base is a point when $v=e$.
For $v=b_r^{\dyn D}$, it is
$\OG^+(n-r+1,2(n-r+1))$, and
for $v=a_r^{\dyn D}$, it is $\mathbb P^{n-r}$.

\begin{example}
	Let $H$ be the Hessenberg space of type $\dyn D_5$ in
	Figure~\ref{fig_D5_example}, with $h_H=(3,5^-,5^-)$.
	Then $j=3$, $r_-=2$, and $r_+=4$.
	Its complementary root set is
	\[
	\Phi^{K_{\dyn A}}(H)=\{e_4+e_5\}=A_4^{\dyn D}=B_4^{\dyn D}.
	\]
	The corresponding type $\dyn A$ Hessenberg function is $h_{\dyn A}=(3,5,5,5,5)$,
	so Lemma~\ref{lem:type-A} gives
	\[
	w_{\dyn A}=(s_2s_1)(s_4s_3s_2)(s_4s_3)s_4.
	\]
	Set $u=w_{\dyn A}^{-1}$ and $v=s_5$.
	Then $v\in W^{K_{\dyn A}}$, and
	$S(v)\cap K_{\dyn A}=\varnothing$.
	Thus the BP condition is automatic.
	By Lemma~\ref{lem:D-quotients},
	$X^{K_{\dyn A}}(v)\cong\mathbb P^1$ is smooth and
	$\Phi^{K_{\dyn A}}(v)=\{e_4+e_5\}$.
	Consequently, $w=s_5w_{\dyn A}^{-1}$ is a smooth BP product,
	and Proposition~\ref{prop:BP_restriction} gives $\Phi(w)=\Phi(u)\sqcup\{e_4+e_5\}=\Phi_H^+$.
	Hence $H_w=H$.
\end{example}

\begin{proof}[Completion of the proof of Theorem~\ref{thm_main}]
	Proposition~\ref{prop:necessity} proves necessity in all three
	types. Propositions~\ref{prop_type_B}, \ref{prop_type_C}, and
	\ref{prop_type_D} prove sufficiency by constructing a smooth
	Schubert variety realizing $H$ whenever
	\eqref{eq:realizability-condition} holds.
\end{proof}

\section{Enumeration of realizable Hessenberg spaces}\label{sec_enumeration}

In this section, we prove the enumeration formulas in
Theorem~\ref{thm:enumeration}.
Let $\RR{X}(n)$ denote the number of realizable lower root
ideals in $\Phi^+(\dyn X_n)$, including the empty and full
ideals. Let
\[
\Cat_r=\frac{1}{r+1}\binom{2r}{r}\qquad(r\geq0)
\]
be the $r$th Catalan number. It counts lattice paths from
$(0,0)$ to $(r,r)$ with east steps $E=(1,0)$ and north steps
$N=(0,1)$ that stay weakly below the line $y=x$.
We refer to~\cite{Stanley_II} for background on Catalan numbers, ballot paths, and other results on lattice path enumeration.

For integers $0\leq m\leq L$, let $\mathcal{P}_m(L)$ be the set of lattice
paths from $(0,0)$ to $(L,m)$ with east steps and north steps, staying weakly below $y=x$. Write
$p_m(L)=|\mathcal{P}_m(L)|$. In particular, $p_0(L)=1$.

\begin{lemma}[{cf.~\cite[Exercise 6.20(b)]{Stanley_II}}]\label{lem:paths}
	There is a bijection between $\mathcal{P}_m(L)$ and the integer sequences satisfying
	\begin{equation}\label{eq:sequences}
		x_1\leq\cdots\leq x_m,\qquad i\leq x_i\leq L.
	\end{equation}
	Moreover,
	\begin{equation}\label{eq:ballot}
		p_m(L)=\binom{L+m}{m}-\binom{L+m}{m-1},
	\end{equation}
	where a binomial coefficient with a negative lower entry is zero.
\end{lemma}
\begin{proof}
	For a path, let $x_i$ be the number of east steps preceding its $i$th
	north step. The path stays below the diagonal exactly when $x_i\geq i$.
	The inverse map sends a sequence to
	\[
	E^{x_1}N E^{x_2-x_1}N\cdots E^{x_m-x_{m-1}}N E^{L-x_m},
	\]
	with the empty sequence corresponding to $E^L$. These constructions are mutually inverse, establishing the bijection.
	
	There are $\binom{L+m}{m}$ unrestricted paths. For a path that crosses
	the diagonal, exchange $E$ and $N$ in the initial segment ending at its
	first visit to $y=x+1$. This produces an unrestricted path to
	$(L+1,m-1)$. Conversely, for $m\geq1$, every path to $(L+1,m-1)$ meets
	the line $x=y+1$. Exchanging $E$ and $N$ in the initial segment
	ending at its first such visit gives the inverse construction.
	Thus there are $\binom{L+m}{m-1}$ forbidden paths.
	For $m=0$, there are none.
\end{proof}

\begin{lemma}\label{lem:identities}
	For every integer $L \geq 0$, the following identities hold:
	\begin{align}
		p_L(L)&=\Cat_L, &p_{L-1}(L)&=\Cat_L\quad(L\geq1),\label{eq:edge}\\
		\sum_{m=0}^{L}p_m(L)&=\Cat_{L+1},\label{eq:sum}\\
		\sum_{m=0}^{L-1}p_m(L)&=\Cat_{L+1}-\Cat_L\quad(L\geq1),\label{eq:truncated}\\
		p_{L-2}(L)&=\Cat_L-\Cat_{L-1}\quad(L\geq2).\label{eq:near-edge}
	\end{align}
\end{lemma}
\begin{proof}
	The first equality in~\eqref{eq:edge} follows from the definition
	of the Catalan numbers. Indeed, setting $m=L$
	in~\eqref{eq:ballot}, we obtain
	\[
	p_L(L)
	=\binom{2L}{L}-\binom{2L}{L-1}
	=\left(1-\frac{L}{L+1}\right)\binom{2L}{L}
	=\frac{1}{L+1}\binom{2L}{L}
	=\Cat_L.
	\]
	For $L\geq1$, every path in $\mathcal P_L(L)$ ends with a
	north step. Deleting this step gives a bijection with
	$\mathcal P_{L-1}(L)$.

	For \eqref{eq:sum}, the map
	\[
	\bigsqcup_{m=0}^{L}\mathcal{P}_m(L)\longrightarrow\mathcal{P}_{L+1}(L+1),
	\qquad S\longmapsto S E N^{L+1-m},
	\]
	is a bijection. Its inverse cuts a Dyck path immediately before its
	last east step. The height $m$ there satisfies $0\leq m\leq L$ and we obtain~\eqref{eq:sum}.
	Subtracting $p_L(L)=\Cat_L$ from~\eqref{eq:sum} proves~\eqref{eq:truncated}.
	
	Finally, appending $NN$ identifies $\mathcal{P}_{L-2}(L)$ with the Dyck
	paths of semilength $L$ ending in~$NN$. Every other such Dyck path
	ends in $EN$. Deleting that final $EN$ gives an arbitrary Dyck path
	of semilength $L-1$. This proves \eqref{eq:near-edge}.
\end{proof}

We will also use the following decomposition. For $1\leq j\leq n-1$,
\begin{equation}\label{eq:last-north}
	\bigsqcup_{k=j}^{n-1}\mathcal{P}_{j-1}(k) \to \mathcal{P}_j(n-1),
	\qquad S \mapsto S N E^{n-1-k}
\end{equation}
is a bijection. Indeed, the added north step is allowed because $k\geq j$.
The inverse cuts immediately before the last north step. For $j=n$,
the union is empty.

\subsection{Proof of Theorem~\ref{thm:enumeration} in type $\dyn{B}$}
We use the notation from Section~\ref{sec_type_B}.
By Theorem~\ref{thm_main} and the description in
Proposition~\ref{prop_type_B}, a lower root ideal $\Phi_H^+$
is realizable if and only if
\begin{equation}\label{eq:B-criterion}
	\Phi^{K_{\dyn A}}(H) \in\{\varnothing, A_r^{\dyn B}, B_r^{\dyn B} \mid 1\leq r\leq n\},
\end{equation}
where $\Phi^{K_{\dyn A}}(H) = \Phi_H^+ \setminus \Phi_{H_{\dyn A}}^+$ (see~Section~\ref{sec_type_A}).

A lower root ideal $\Phi_{H_{\dyn A}}^+$ of type $\dyn A_{n-1}$
is uniquely determined by its Hessenberg function $h_{\dyn A}$, whose values satisfy
$i\leq h_{\dyn A}(i)\leq n$ and
$h_{\dyn A}(1)\leq\cdots\leq h_{\dyn A}(n)$. Hence the case
$\Phi^{K_{\dyn A}}(H)=\varnothing$ contributes $p_n(n)=\Cat_{n}$.

Fix $1\leq r\leq n$.
If $\Phi^{K_{\dyn A}}(H) = A_r^{\dyn B}$ or $B_r^{\dyn B}$, the type $\dyn A$ ideal
contains all roots $e_i-e_k$ with $r\leq i<k\leq n$.
Equivalently,
\[
h_{\dyn A}(i)=n\quad(r\leq i\leq n),
\qquad i\leq h_{\dyn A}(i)\leq n\quad(1\leq i<r),
\]
and the first $r-1$ entries $h_{\dyn A}(1),\ldots,h_{\dyn A}(r-1)$
form a weakly increasing sequence.
Conversely, any such type $\dyn A$ ideal can be combined
with $A_r^{\dyn B}$ or $B_r^{\dyn B}$ to form a lower root ideal.
Thus there are $p_{r-1}(n)$ choices for these entries.
When $r=1$, only the empty sequence occurs, so $p_0(n)=1$.

The only repetition among the nonempty sets in
\eqref{eq:B-criterion} is $A_n^{\dyn B} = B_n^{\dyn B} = \{e_n\}$. Its contribution is
$p_{n-1}(n)=\Cat_{n}$. Consequently,
\begin{align*}
	\RR{B}(n)
	&=\Cat_{n}+2\sum_{r=1}^{n}p_{r-1}(n)-p_{n-1}(n)\\
	&= \Cat_n + 2 (\Cat_{n+1} - \Cat_n) - \Cat_n \\
	&=2(\Cat_{n+1}-\Cat_{n}),
\end{align*}
by Lemma~\ref{lem:identities}.  This proves the statement. \hfill \qedsymbol

\subsection{Proof of Theorem~\ref{thm:enumeration} in type $\dyn C$}
Let $H$ be a Hessenberg space of type $\dyn C_n$ of index~$j$. Denote by $h = h_H \colon [j] \to [2n]$ the corresponding Hessenberg function. Recall from Theorem~\ref{thm_main} (and~\eqref{eq:realizability-condition}) that $H$ is realizable if and only if  $h(j-1)+h(j) \leq 2n$.

\smallskip
\noindent
\textsf{Case 1. $h(j) \leq n$.}
The criterion \eqref{eq:realizability-condition} is automatic. For each fixed
$1\leq j\leq n$, the possible sequences $(h(1),\dots,h(j))$ are precisely those satisfying
\[
i\leq h(i),\qquad h(1)\leq\cdots\leq h(j)\leq n,
\]
and hence are counted by $p_j(n)$. Their total number is
\begin{equation}\label{eq:C-low}
	\sum_{j=1}^{n}p_j(n)=\Cat_{n+1}-1.
\end{equation}
The full ideal, which is the unique ideal of index $0$, is not included in this count.

\smallskip
\noindent
\textsf{Case 2. $h(j) > n$.}
Set $k=2n-h(j)$. Then $j\leq k\leq n-1$, and the
realizability criterion is equivalent to
\[
h(1)\leq\cdots\leq h(j-1)\leq k,
\qquad i\leq h(i)\quad(1\leq i<j).
\]
For fixed $k$, there are $p_{j-1}(k)$ choices for the first $j-1$ entries of $h$.
When $j=1$, only the empty sequence occurs, so each $k$ contributes $p_0(k)=1$.

By
\eqref{eq:last-north}, the number for a fixed $1\leq j\leq n-1$ is
\[
\sum_{k=j}^{n-1} p_{j-1}(k) = p_j(n-1).
\]
For $j=n$ this case is empty.
Thus its total contribution is
\begin{equation}\label{eq:C-high}
	\sum_{j=1}^{n-1}p_j(n-1)=\Cat_{n}-1.
\end{equation}
Adding the unique full ideal to \eqref{eq:C-low} and
\eqref{eq:C-high} gives
\[
\RR{C}(n)=1+(\Cat_{n+1}-1)+(\Cat_{n}-1)=\Cat_{n+1}+\Cat_{n}-1.
\]
This proves the statement. \hfill \qedsymbol

\subsection{Proof of Theorem~\ref{thm:enumeration} in type $\dyn D$}
Let $H$ be a Hessenberg space of type $\dyn D_n$ of index~$j$. Denote by $h = h_H \colon [j] \to [2n]^{\ast}$ the corresponding Hessenberg function. Recall from Theorem~\ref{thm_main} (and~\eqref{eq:realizability-condition}) that $H$ is realizable if and only if
\[
h(j)\leq n^\varepsilon\text{ for some }\varepsilon\in\{-,+\},
\qquad\text{or}\qquad j=n-2.
\]

\smallskip
\noindent \textsf{Case 1. $0 \leq j \leq n-3$.}
When $j=0$, we obtain the full ideal that is realizable.
For $1 \leq j \leq n-3$, the columns after $j$ are full. By Remark~\ref{rmk_increasing} and condition~\eqref{eq:realizability-condition}, the Hessenberg function of a realizable ideal satisfies
\[
i\leq h(i)\quad(1\leq i\leq j),\qquad
h(1)\leq\cdots\leq h(j)\leq n^\varepsilon
\]
for some $\varepsilon\in\{+,-\}$.
Conversely, any such sequence, together with the
full columns after $j$, determines a unique realizable
lower root ideal of index $j$.

The case $h(j)\leq n-1$ contributes $p_j(n-1)$.
For $h(j)=n^+$, start with the $p_j(n)$ sequences satisfying
$h(j)\leq n^+$ and subtract the $p_j(n-1)$ sequences satisfying
$h(j)\leq n-1$. This gives $p_j(n)-p_j(n-1)$.
The case $h(j)=n^-$ contributes the same number.
Thus the contribution $F_j$ is
\begin{equation}\label{eq:F}
	F_j=p_j(n-1)+2\bigl(p_j(n)-p_j(n-1)\bigr)
	=2p_j(n)-p_j(n-1).
\end{equation}
The same expression gives $F_0=1$, accounting for the full ideal.

\smallskip
\noindent \textsf{Case 2. $j=n-2$ or $n-1$.}
Set
\[
\Gamma_n=\{e_i-e_k \mid 1\leq i<k\leq n\}
\cup\{e_i+e_n \mid 1\leq i<n\}.
\]
For a lower root ideal $\Phi_H^+$, we have
\begin{equation}\label{eq:Gamma}
	\Phi_H^+\subseteq\Gamma_n
	\iff e_{n-2}+e_{n-1} \notin \Phi_H^+
	\iff \ind(H)\in\{n-2,n-1\}.
\end{equation}
If these equivalent conditions hold, then $H$ is realizable
by condition~\eqref{eq:realizability-condition}.

For the counting argument below, extend $h$ to $[n-1]$
by setting $h(n-1)=n+1$ when $j=n-2$.
The lower root ideals contained in $\Gamma_n$ correspond
bijectively to sequences $(h(1),\dots,h(n-1))$ satisfying
\[
h(1)\leq\cdots\leq h(n-1),\qquad i\leq h(i)\leq n+1,
\]
where the inequalities are understood in the partial order
on $[2n]^*$.
Indeed, Remark~\ref{rmk_increasing} gives monotonicity up
to the index. If $j=n-2$, the last column is full and $h(n-2) \leq n+1 = h(n-1)$, so the entire sequence is weakly increasing.
Conversely, any such sequence determines a lower root ideal in $\Gamma_n$ by the column description in Section~\ref{subsection_Hess_ftn_type_D}.

If neither $n^-$ nor $n^+$ occurs, the values lie in the chain
$1<\cdots<n-1<n+1$. Replacing each occurrence of $n+1$ by $n$ gives a bijection with the sequences counted by $p_{n-1}(n)$.

Fix $\varepsilon\in\{+,-\}$. If $n^\varepsilon$ occurs,
then every subsequent entry is either $n^\varepsilon$ or
$n+1$. In particular, $n^{-\varepsilon}$ cannot occur.
For this fixed sign, the sequences are counted by
$p_{n-1}(n+1)-p_{n-1}(n)$.

Therefore, the combined contribution of the last two
indices is
\begin{align}
	Q_n&=p_{n-1}(n) + 2(p_{n-1}(n+1) - p_{n-1}(n)) = 2p_{n-1}(n+1)-p_{n-1}(n)\notag\\
	&=2(\Cat_{n+1}-\Cat_{n})-\Cat_{n}
	=2\Cat_{n+1}-3\Cat_{n}.\label{eq:Q}
\end{align}
Here we used \eqref{eq:near-edge} with $L=n+1$ and
\eqref{eq:edge} with $L=n$.

By Lemma~\ref{lem:identities},
\begin{align*}
	\sum_{j=0}^{n-3}p_j(n)
	&=\Cat_{n+1}-p_{n-2}(n)-p_{n-1}(n)-p_n(n)\\
	&=\Cat_{n+1}-3\Cat_{n}+\Cat_{n-1},\\
	\sum_{j=0}^{n-3}p_j(n-1)
	&=\Cat_{n}-p_{n-2}(n-1)-p_{n-1}(n-1)
	=\Cat_{n}-2\Cat_{n-1}.
\end{align*}
Combining
\eqref{eq:F} and \eqref{eq:Q} now proves the type $\dyn D$ formula:
\begin{align*}
	\RR{D}(n)
	&=\sum_{j=0}^{n-3}\bigl(2p_j(n)-p_j(n-1)\bigr)+Q_n\\
	&=2(\Cat_{n+1}-3\Cat_{n}+\Cat_{n-1})-(\Cat_{n}-2\Cat_{n-1})
	+2\Cat_{n+1}-3\Cat_{n}\\
	&=4\Cat_{n+1}-10\Cat_{n}+4\Cat_{n-1}.
\end{align*}
This proves the statement. \hfill \qedsymbol

\subsection*{Declaration on the Use of AI Tools}
The authors used ChatGPT (OpenAI) to generate HTML files for visualizing data previously prepared by the authors and to assist with language editing. It was also used to review standard binomial identities and their proofs in Section~\ref{sec_enumeration}. The main results and the essential arguments of their proofs were developed by the authors. The authors take full responsibility for the manuscript.





\end{document}